\documentclass{amsart}

\usepackage{a4wide,url,todonotes,tikz,tikz-cd,hyperref} 
\usetikzlibrary{shapes,shapes.geometric,arrows,fit,calc,positioning,arrows,automata}

\newtheorem{theorem}{Theorem}[section]

\newtheorem{corollary}[theorem]{Corollary}
\newtheorem{lemma}[theorem]{Lemma}
\newtheorem{proposition}[theorem]{Proposition}

\newcommand{\thistheoremname}{}
\newtheorem*{genericthm}{\thistheoremname}
\newenvironment{namedthm}[1]
  {\renewcommand{\thistheoremname}{#1}%
   \begin{genericthm}}
  {\end{genericthm}}

\theoremstyle{remark}
\newtheorem{definition}[theorem]{Definition}
\newtheorem{example}[theorem]{Example}
\numberwithin{equation}{section}

\theoremstyle{remark}
\newtheorem{remark}[theorem]{Remark}

\def\R{\mathbb{R}}

\def\N{\mathbb{N}}
\def\Z{\mathbb{Z}}

\newcommand{\bsigma}{\boldsymbol{\sigma}}
\newcommand{\btau}{\boldsymbol{\tau}}

\def\tt{\mathcal{T}}

\def\xx{\mathcal{X}}

\def\be{\mathbf{e}}

\def\bu{\mathbf{u}}
\def\bv{\mathbf{v}}
\def\bw{\mathbf{w}}
\def\bx{\mathbf{x}}
\def\by{\mathbf{y}}
\def\bz{\mathbf{z}}
\def\bone{\mathbf{1}}

\def\A{\mathcal{A}}
\def\B{\mathcal{B}}

\newcommand{\Lang}{\mathcal{L}} 
\newcommand{\Langs}{\mathcal{L}_{\bsigma}} 
\newcommand{\Langsn}[1]{\mathcal{L}_{\bsigma}^{(#1)}} 
\newcommand{\cdens}[1]{\mathrm{CoincDens}_{#1} } 

\newcommand{\vertiii}[1]{{\left\vert\kern-0.25ex\left\vert\kern-0.25ex\left\vert #1 
    \right\vert\kern-0.25ex\right\vert\kern-0.25ex\right\vert}}

\newcommand{\abs}[1]{\left|#1\right|}

\newcommand{\inter}[1]{%
  {\kern0pt#1}^{\mathrm{o}}%
}

\newcommand{\tr}[1]{\vphantom{#1}^t \!#1}

\usepackage{color}

\DeclareMathOperator{\dens}{dens}

\title[Pure discrete spectrum of one-dimensional $S$-adic tilings]{Pure discrete spectrum of one-dimensional $\boldsymbol{S}$-adic tilings}

\author{V.~Berth\'e}
\author{C.~M\"ullner}
\author{Y.~Nagai} 
\author{W.~Steiner}
\author{J.~M.~Thuswaldner}

\address[V.B. \& W.S.]{Universit\'e de Paris, CNRS, IRIF, F-75006 Paris, France}
\email{berthe@irif.fr}
\email{steiner@irif.fr}
\thanks{
This work was supported by the ERC grant DynAMiCs (101167561) of the European Research Council, by the bilateral grant SYMDYNAR (ANR-23-CE40-0024 and FWF~I~6750) of the Agence Nationale de la Recherche and the Austrian Science Fund, and by the ANR project IZES (ANR-22-CE40-0011).}
\address[C.M.]{Institut f\"ur Diskrete Mathematik und Geometrie, TU Wien, Wiedner Hauptstr. 8-10,
1040 Wien, Austria}
\email{clemens.muellner@tuwien.ac.at}
\address[Y.N.]{Center for General Education, Shinshu University, 3-1-1 Asahi, Matsumoto, Nagano, 390-8621, Japan}
\email{ynagai@shinshu-u.ac.jp}
\address[J.M.T.]{Chair of Mathematics and Statistics, University of Leoben, Franz-Josef-Strasse 18, A-8700 Leoben, Austria}
\email{joerg.thuswaldner@unileoben.ac.at}

\date{\today}

\begin{document}

\begin{abstract}
Let $S$ be a set of substitutions over a finite alphabet.
Sequences of substitutions from this set, i.e., elements of $S^\mathbb{N}$, define \emph{$S$-adic sequences} and tilings of the line by intervals, so-called \emph{$S$-adic tilings}. We give a combinatorial criterion for an \emph{$S$-adic tiling flow} to have pure discrete spectrum. This criterion extends known criteria in the sense that it also works for \emph{nonunimodular} substitutions. Moreover, it is easier to state than the criteria that have been established so far.  Using this new criterion, we provide a metric result on pure discrete spectrum of $S$-adic tiling flows (again including the nonunimodular case) under a Pisot type condition. Our proofs are completely different from the proofs employed to obtain pure discrete spectrum of $S$-adic tiling flows in the unimodular case. They are based on a criterion for discreteness of diffraction measures that goes back to Gouéré (2005). We apply our results to the \emph{Reverse algorithm}, a multidimensional continued fraction algorithm that generates sequences of matrices that are not all unimodular.  Superimposing substitutions on these matrices, we exhibit a class of nonunimodular $S$-adic sequences that give rise to $S$-adic tiling flows having pure discrete spectrum. In further examples we show pure discrete spectrum results for $S$-adic sequences defined in terms of Fibonacci and Thue--Morse substitutions, as well as for regular Toeplitz sequences.
\end{abstract}

\maketitle
	
\section{Introduction}

\subsection{Context of the paper}
In 1982, Rauzy \cite{Rauzy:82} proved that a substitutive dynamical system, or, equivalently, a one-dimensional substitutive tiling flow, that is defined in terms of the \emph{Tribonacci substitution} has pure discrete measure theoretic spectrum. Rauzy's paper is one of the starting points of extensive research on substitutive dynamical systems and associated one-dimensional substitutive tiling flows; for surveys on the topic, see e.g.~\cite{Fogg02,Queffelec:10}. A~fundamental problem here is to exhibit classes of substitutions that give rise to pure discrete measure theoretic spectrum. An important conjecture in this context is the \emph{Pisot substitution conjecture}, which states that this is true for each substitution that acts contractively in a codimension one space (a so-called \emph{Pisot substitution}, whose exact definition is given later); for a survey on the topic, we refer to~\cite{AkiBBLS}. Although there exist many partial results (most notably \cite{Barge-Kwapisz:06,Barge:16,Barge15}) and algorithmic criteria for checking pure discrete spectrum for a single substitution (like, for instance, \cite{Livshits:87,Livshits:92,Ito-Rao:06,ST:09,AL11,AM:2020}), this conjecture remains still open. Another important research direction concerns the investigation of spectral properties of substitutions that are not related to tiling flows with pure discrete spectrum; see the recent survey~\cite{BS:23}. 

Solomyak~\cite{Solomyak:97} considers substitutive tilings and tiling flows in higher dimensions and provides  pure discrete spectrum results in this more general setting; see also \cite{Solomyak:2005}. Complementing a result of Dworkin~\cite{Dworkin} (see also~\cite{Hof}), Lee et al.~\cite{LeeMoodySolomyak:02} show in a very general context that pure discrete measure theoretic spectrum of a tiling flow is equivalent to pure discreteness of the diffraction measure of (control points of) the tiling. This equivalence is  also discussed in the survey~\cite{BaakeLenz:17}. It allows one to use the theory of diffraction measures in order to prove pure discrete spectrum results. In particular, thanks to this equivalence, in the present paper, a criterion for discreteness of the diffraction measure provided by Gou\'er\'e~\cite{Gouere:05} will be applicable. Note that one of the strengths of Gou\'er\'e's approach is that it applies in the general setting of   uniformly discrete subsets of the  Euclidean space.

 The present paper is devoted to pure discrete spectrum results of a generalization of one-dimensional substitutive tiling flows. This generalization is motivated for instance by continued fraction algorithms or interval exchange transformations. In particular, we are interested in one-dimensional tiling flows that are defined in terms of sequences of substitutions, so-called \emph{$S$-adic tiling flows}. This includes the case of the symbolic {\em $S$-adic dynamical systems}, as their dynamics is determined by the dynamics of $S$-adic tiling flows whose tiles have constant length; see the introduction of~\cite{Sadun:16}. Again, Rauzy was one of the pioneers in studying such objects in the symbolic setting. He investigated $S$-adic systems related to the classical continued fraction algorithm; see~\cite{Arnoux-Rauzy:91}. It turned out that the problem of proving pure discrete spectrum results for $S$-adic tiling flows is much harder than for substitutive tiling flows. 
It was only in 2019 that Berth\'e et al.~\cite{BeStTh,BST:23,ABMST:25} started a first systematic theory on pure discrete spectrum for unimodular $S$-adic sequences.
 This theory hinges on $S$-adic Rauzy fractals, some geometric objects, that allow one to ``see'' the group rotation to which the $S$-adic dynamical systems are isomorphic.
 In the nonunimodular case, Rauzy fractals involve products of nonArchimedean spaces.

In the present paper, our aim is threefold. Firstly, we generalize the theory of $S$-adic tiling flows with pure discrete spectrum to nonunimodular substitutions; secondly, we give easier criteria for $S$-adic systems to have pure discrete spectrum; and thirdly, we provide shorter and completely different proofs of the pure discrete spectrum results. These proofs no longer need $S$-adic Rauzy fractals and are even valid if some of the occurring substitutions have singular incidence matrices. A~detailed outline of the paper is provided in Section~\ref{sec:outline}.

In a forthcoming paper, generalizing results of Host~\cite{Host:86}, we study eigenvalues of $S$-adic tiling flows.

%
%

\subsection{Outline and contributions of the present work}\label{sec:outline}
In Section~\ref{sec:prelim}, we provide all the basic definitions and concepts that will be used throughout the paper. The main objects here are substitutions, $S$-adic dynamical systems, and $S$-adic tiling flows. Although we mainly deal with tilings of the line, several auxiliary results only depend on the combinatorics of the tilings and not on the length of the respective tiles. Therefore, Sections~\ref{sec:balance} and~\ref{sec:coincidence} are mainly written in a combinatorial context. In particular, Section~\ref{sec:balance} deals with frequencies of subwords in biinfinite sequences and with balanced words and languages. Section~\ref{sec:coincidence} provides results around the so-called super coincidence condition. For substitutive dynamical systems, this condition is known to be equivalent to pure discreteness of the spectrum. We provide results on super coincidences that are then applied to the case of $S$-adic tilings. In Section~\ref{sec:critpure}, we discuss results from the spectral theory of tiling spaces. In particular, we recall that, under certain conditions, pure discrete spectrum of a tiling flow is equivalent to discreteness of the diffraction measure of the underlying tiling. Moreover, we state a criterion of Gou\'er\'e~\cite{Gouere:05} for the discreteness of the diffraction measure and immediately apply it to tiling flows that are defined in terms of regular Toeplitz sequences. Section~\ref{sec:SadicPure} forms the core part of our paper. We start by proving a result on unique ergodicity of $S$-adic tiling flows. After that, we establish Theorem~\ref{th:sadicPDS}, a~quite light and general combinatorial criterion for pure discrete spectrum of $S$-adic tiling flows. Using Theorem~\ref{th:sadicPDS}, we establish Theorem~\ref{theo:main}, a~metric version of this result stating that, under a Pisot type condition, almost all $S$-adic tiling flows have pure discrete spectrum. In Section~\ref{sec:example}, we apply our theory to classes of $S$-adic tiling flows. We first investigate $S$-adic tiling flows related to the Reverse continued fraction algorithm and prove that generically they have pure discrete spectrum. We end the paper with an investigation of $S$-adic tiling flows that are defined in terms of the Fibonacci and the Thue--Morse substitutions. This setting can easily be generalized to larger classes of $S$-adic tiling flows that are defined using two substitutions.

\begin{remark}
At the  time  of  writing,  various proofs  of the Pisot conjecture established with AI tools   in the
substitutive and $S$-adic case  have been  put forward; see in particular \url{
https://hexagonmath.org/2612.00557},  \url{https://doi.org/10.5281/zenodo.25058667}, and \url{https://github.com/smilexiaoyu/pisot-substitution-paper}.
The results of the present paper are not crucially affected by these new results. If they turn out to be true, one can just omit the according condition in our main results.
    \end{remark}

\section{Preliminaries}\label{sec:prelim}

In the present section, we set up the basic notation and define fundamental objects of our study: substitutions, $S$-adic dynamical systems, and $S$-adic tiling flows.

\subsection{Substitutions and $S$-adic dynamical systems}
We start with terminology around finite and biinfinite words. For a fixed integer $d\ge 2$, let $\A=\{1,\ldots,d\}$ be an alphabet. Let $\A^*$ be the set of finite words formed by letters taken from $\A$.  For a word $u \in \A^*$, let $|u|$ be the number of its letters. The unique word $\epsilon\in \A^*$ with $|\epsilon|=0$ is called the \emph{empty word}. For $u,v\in \A^*$ with $v\not=\epsilon$, let $|u|_v$ be the number of occurrences of the word $v$ in $u$. The map $\mathbf{l}:\A^* \to \N^d$, $u\mapsto \tr\, (|u|_1,\ldots,|u|_d)$ is called the \emph{abelianization map}.

The elements of $\A^\Z$ are called \emph{biinfinite words}.  Let $w=\cdots w_{-1}.w_0w_1\cdots\in \A^\Z$ be given; note that we indicate the location of the index zero by a decimal point. We say that $w$ has \emph{uniform word frequencies} if, for each $v\in\A^*\setminus\{\epsilon\}$, the limit
\[
f_v(w)=\lim_{n\to \infty} \frac{|w_{k_n}\cdots w_{\ell_{n-1}}|_v}{\ell_n-k_n} 
\]
exists for all sequences $k_n,\ell_n$ such that $\ell_n{-}k_n \to \infty$ (and, hence, does not depend on the sequences).  The quantity $f_v(w)$ is called the \emph{frequency of $v$ in $w$}. If $f_i=f_i(w)$ exists for each $i \in \A$, then we say that $w$ admits \emph{uniform letter frequencies} and call $\tr\, (f_1,f_2,\ldots, f_d)$ the \emph{(uniform) letter frequency vector} of $w$.

A~\emph{substitution} over an alphabet~$\A$ is a  morphism $\sigma: \A^* \to \A^*$ that is \emph{nonerasing} in the sense that $|\sigma(i)|\ge 1$ for each $i \in \A$. Moreover, to avoid pathologies, we assume that each $j\in \A$ occurs in some image $\sigma(i)$, $i\in \A$. The \emph{incidence matrix} of a substitution~$\sigma$ over the alphabet~$\A$ is $M_\sigma=(|\sigma(j)|_i)_{i,j\in \A}$. It is an abelianized version of~$\sigma$ and satisfies $\mathbf{l}(\sigma(u)) = M_\sigma \mathbf{l}(u)$ for each word $u\in \A^*$. Our assumption on the occurrence of each  letter in~$\A$ in some image of a letter entails that an \emph{incidence matrix cannot contain a row of zeros} (which is, of course, certainly true if $M_\sigma$ is regular). A~substitution~$\tau$ on the alphabet~$\A$ is called a \emph{Pisot substitution} if the characteristic polynomial of its incidence matrix $M_\tau$ is the minimal polynomial of a Pisot number. Because $M_\tau$ is primitive in this case (see~\cite[Proposition~1.3]{CS:01}), the Perron--Frobenius theorem implies that it has a dominant right eigenvector~$\bu_\tau$ and a dominant left eigenvector~$\bv_\tau$. Both of these vectors have strictly positive entries. 

We often consider sequences $(\sigma_n)_{n\in \N}$ of substitutions. To keep the notation light, the associated sequence of incidence matrices $(M_{\sigma_n})_{n\in \N}$ is often just denoted by $(M_n)_{n\in \N}$. Let $S$ be a set of substitutions over a finite alphabet~$\A$. Observe again that $\bsigma=(\sigma_n)_{n\in \N}\in S^\N$ is a sequence of substitutions, hence, by our convention, its associated sequence of incidence matrices does not contain a matrix with a row of zeros. We will use the notation
\[
\sigma_{[m,n)} = \sigma_{m}\circ \cdots \circ\sigma_{n-1} \qquad (m<n).
\]
An analogous notation will be used for products of consecutive incidence matrices $M_m,\ldots,M_{n-1}$, i.e., for $m<n$ we set $M_{[m,n)}=M_m \cdots M_{n-1}$.

For $m\in\N$ let 
\[
\Langsn{m}=
\{v \in \A^*\;:\; v \hbox{ is a factor of }\sigma_{[m,n)}(a) \hbox{ for some } a\in\A,\, n>m\}
\] 
be the \emph{language of order }$m$ associated with~$\bsigma$, and set $\Langs=\Langsn{0}$. We call $\omega\in\A^\Z$ an \emph{$S$-adic sequence} or a \emph{limit word} of~$\bsigma$ if there is a sequence $(\omega^{(n)})_{n\in \N}$ with $\omega^{(n)}=\cdots\omega_{-1}^{(n)}.\omega_0^{(n)}\omega_1^{(n)}\cdots\in\A^\Z$ such that
\[
\omega^{(n)}=\sigma_n(\omega^{(n+1)}) \quad\text{and}\quad \omega_{-1}^{(n)}\omega_0^{(n)} \in \Langsn{n} \qquad (n\ge 0). 
\]
For convenience, we set $\omega=\omega^{(0)}$. Let $X_\omega=\overline{\{\Sigma^k \omega\,:\, k\in \mathbb{Z}\}}$ be the closure of the orbit of $\omega$ under the shift map~$\Sigma$.   The  symbolic dynamical system  $(X_\omega, \Sigma)$ is  a \emph{shift}, that is, a shift-invariant closed subset of  $\A^\Z$.

Following~\cite{BeStTh}, we say that $\bsigma=(\sigma_n)_{n\in \N}$ is \emph{primitive} if for each $m$ there is $n>m$ such that $M_{[m,n)}$ is positive. If $\bsigma$ is primitive, then the dynamical system $(X_\omega,\Sigma)$ is uniformly recurrent (see \cite[Theorem~5.2]{Berthe-Delecroix}) in the sense that every subword of a sequence  $\omega'\in X_\omega$ occurs in~$\omega'$ infinitely often and with bounded gaps. Moreover, in case of primitivity, $(X_\omega,\Sigma)$  does not depend on the choice of the limit word $\omega$; see e.g.\ \cite[Proposition~3.5.3]{Thus:20}. Thus it makes sense to set $(X_{\bsigma},\Sigma)=(X_\omega,\Sigma)$. This dynamical system is called an \emph{$S$-adic dynamical system}. In the special case when $\sigma_n=\sigma$ for all $n\in \N$, the system $(X_{(\sigma)},\Sigma)=(X_\sigma,\Sigma)$ is called \emph{substitutive dynamical system} of~$\sigma$.

A~sequence $\bsigma=(\sigma_n)_{n\in \N}$ of substitutions has a  \emph{generalized right eigenvector}~$\bu$ if 
\begin{equation}\label{eq:furst}
\bigcap_{n\in\N} M_{[0,n)}\R^d_+ = \R_+ \bu .
\end{equation}
In this case, we also say that the cone on the right hand side of \eqref{eq:furst} is \emph{one-dimensional}.
If there is a substitution~$\tau$ having positive incidence matrix, $\ell\in \N$, and a strictly increasing sequence $(n_k)_{k\in\N}$ of integers such, that for each $k\in\N$, we have $\sigma_{[n_k,n_k+\ell)} = \tau$, then $\bsigma$ admits a generalized right eigenvector. This observation goes back to Furstenberg~\cite[pp.~91--95]{Furstenberg:60}; for a short proof we refer for instance to the proof of \cite[Proposition~3.5.5]{Thus:20}.  

For any $\bu,\bw\in\R^d\setminus\{\mathbf{0}\}$ with $\bu\not\in\bw^{\bot}$, let
\begin{equation*}
\begin{array}{crclrcl}
\pi_{\bu,\bw}:\;& \R^d &\to& \bw^\bot,\quad&
\bx &\mapsto& \bx - \frac{\langle \bx, \bw \rangle}{\langle\bu ,\bw\rangle}\bu, 
\quad\hbox{and}\\
\tilde \pi_{\bu,\bw}:\;&\R^d &\to& \R\bu,\quad&
\bx &\mapsto& \frac{\langle \bx, \bw \rangle }{\langle\bu, \bw\rangle}\bu , 
\end{array}
\end{equation*}
denote the projection to $\bw^\bot$ along $\R\bu$ and the projection to $\R\bu$ along $\bw^\bot$, respectively.

Let $\be_1, \ldots, \be_d$ be the standard basis vectors of $\R^d$. For a pair $(\bx,i)\in \Z^d \times \A$, we define the \emph{tip}
\[
[\bx,i] = \{\bx + \vartheta \be_i \,:\;  \vartheta \in [0,1] \}, 
\]
and call $i$ the \emph{type} of $[\bx, i]$. Let $\mathcal{G}=\{[\bx,i]\,:\, \bx\in \Z^d,\, i\in \A\}$ be the set of all tips.  Let $\sigma$ be a substitution on the alphabet~$\A$. The \emph{one-dimensional geometric realization} of~$\sigma$ acts on tips and is given by (see \cite[Section~1]{AI:01})
\begin{equation}\label{eq:geometricrealization}
E_1(\sigma)[\bx,i] = \big\{[M_\sigma \bx + \mathbf{l}(p), j]:\, \mbox{$j \in \A$, $p\in\A^*$ such that $pj$ is a prefix of $\sigma(i)$}\big\}.
\end{equation}
By taking unions, the domain of $E_1(\sigma)$ can naturally be extended to subsets of~$\mathcal{G}$. 

Let $\tau$ be a Pisot substitution. We say that $[\bx,i],[\by,j]\in\mathcal{G}$ have \emph{the same $\tau$-height} if 
\[
\mathrm{int}(\tilde \pi_{\bv_\tau,\bv_\tau}[\bx,i]) \cap \mathrm{int}(\tilde \pi_{\bv_\tau,\bv_\tau}[\by,j]) \neq \emptyset;
\] 
see~\cite[Section~4.1]{Ito-Rao:06}, where $\tilde\pi_{\bu_\tau,\bv_\tau}$ is used instead of $\tilde\pi_{\bv_\tau,\bv_\tau}$ (which does not change the condition because the coordinates of 
$\bu_\tau$ and $\bv_\tau $ are positive; however, for us it is more convenient to work with an orthogonal projection). 

Let $w=\cdots w_{-1}.w_0w_1\cdots \in \A^\Z$ be given. 
We define the two-sided \emph{broken line} 
\[
\B(w)= \{[\mathbf{l}(w_0\cdots w_{k-1}),w_k] \;:\; k\ \ge 0 \} \cup \{[-\mathbf{l}(w_{k}\cdots w_{-1}),w_{k}] \;:\; k \le -1 \};
\]
cf.\ the bi-infinite strands defined in \cite[Section~2]{Barge-Kwapisz:06}.
We say that $[\by,j]\in \B(w)$ is the \emph{$k$-th tip} or \emph{tip of index~$k$} in~$\B(w)$ if the sum of the coordinates of~$\by$ equals~$k$. By definition, for each $k\in \Z$, there exists exactly one tip of index~$k$ in~$\B(w)$.
The tilings we are going to study are projections of broken lines. To derive properties of these tilings, we need some notation and auxiliary results (cf.\ \cite[Section~5.7]{BST:10} for related results in the context of substitutive broken lines) that will be developed in the following two sections.

\subsection{Tiling spaces defined in terms of $S$-adic sequences}\label{sec:tilingdef}

We define tiles and tilings of~$\R$; see~e.g.~\cite[Section~2.1]{AL11} for similar definitions in a more general context. To each $i\in\A$, associate a real number $\ell_i >0$.\footnote{The numbers $\ell_i$ do not need to be pairwise distinct.}  For $i\in\A$, the \emph{prototile of type~$i$} is then a pair $([0,\ell_i], i)$. A \emph{tile of type~$i$} is a translation $([0,\ell_i],i)+g=([g,g{+}\ell_i],i)$ of a prototile by some $g\in \R$. Its \emph{support} $\mathrm{supp}(([0,\ell_i],i)+g)$ is the interval $[g,g{+}\ell_i]$. The \emph{length}~$|T|$ of a tile~$T$ is the Lebesgue measure of its support.  A~finite set of tiles is called a \emph{patch}. If $P$ is a patch, then we write $P{+}g=\{T{+}g\,:\, T \in P\}$. Two patches $P$ and~$Q$ are called \emph{translation equivalent} if $Q=P{+}g$ for some $g\in \R$. The support $\mathrm{supp}(P)$ of a patch~$P$ is the union of the supports of the tiles contained in~$P$. 
A~\emph{tiling} with prototiles $\{([0,\ell_i],i)\,:\, i\in \A\}$ is a set~$\mathcal{T}$ of tiles of the form $([0,\ell_i],i) {+} g$ (with $i\in\A$ and $g \in \R$) whose supports have disjoint interior and whose union equals~$\R$. A~finite subset of~$\mathcal{T}$ is called $\mathcal{T}$-patch. We will use $\mathrm{supp}(M)$ also for an infinite subset~$M$ of a given tiling~$\mathcal{T}$.

Consider a tiling~$\tt$ of~$\R$. For real numbers $y<z$ and a $\tt$-patch $P$, set
\[
L_{[y,z]}(P) =\# \{ g \in \R \,: P + g \text{ is a $\tt$-patch with $\mathrm{supp}(P+g) \cap [y,z] \not=\emptyset $}  \}.
\]
This is  the number of translates of~$P$ occurring in~$\tt$ whose supports have nonempty intersection with the interval $[y,z]$. In analogy with the symbolic setting, we say that the patch~$P$ has \emph{uniform patch frequency} in $\tt$ if
\begin{equation} \label{e:upf}
\mathrm{upf}(P) = \lim_{n\to\infty} \frac{L_{[y_n,z_n]}(P)}{z_n-y_n}
\end{equation}
exists for all sequences $y_n,z_n$ with $z_n-y_n\rightarrow\infty$ as $n\rightarrow\infty$. We say that $\tt$ has \emph{uniform patch frequencies} if the uniform patch frequency exists for each patch~$P$ of~$\tt$.

The \emph{tiling space}~$\xx_{\tt}$ is the set of all tilings of~$\R$ whose patches are translation equivalent to the patches of a given tiling~$\tt$. We equip $\xx_{\tt}$ with the \emph{rubber metric} 
\[
\rho(\mathcal{S}_1,\mathcal{S}_2) = \min(1,\tilde\rho(\mathcal{S}_1,\mathcal{S}_2))
\] 
with
\[
\begin{split}
\tilde\rho(\mathcal{S}_1,\mathcal{S}_2)  = 
\inf\big\{& \varepsilon\;:\;  \text{there exist an $\mathcal{S}_1$-patch $P$ and an $\mathcal{S}_2$-patch $Q$ such that } 
\\
& \mathrm{supp}(P)\supset [-\tfrac1\varepsilon,\tfrac1\varepsilon],\, \mathrm{supp}(Q) \supset [-\tfrac1\varepsilon,\tfrac1\varepsilon] \text { and }
Q=P+g \text{ for some } g\in[-\varepsilon,\varepsilon]
\big\}
\end{split}
\]
for $\mathcal{S}_1,\mathcal{S}_2\in \xx_\tt$; see e.g.~Solomyak~\cite[Section~1]{Solomyak:97}. It follows from~\cite{Radin-Wolff:92} that $\xx_\tt$ is a compact space w.r.t.\ the topology induced by this metric. 

Let $P$ be a patch of a tiling $\tt \in \xx_{\tt}$ and $U \subset \R$ be measurable. Then we define the \emph{cylinder}
\begin{equation} \label{eq:cylinder}
X_{P,U}=\{\mathcal{S}\in \xx_{\tt} \;:\; \text{$P-t$ is a patch of $\mathcal{S}$ for some $t\in U$} \}.
\end{equation}
Together with the homeomorphism $\Gamma_t: \xx_{\tt}\to\xx_{\tt}$, $\mathcal{S} \mapsto \mathcal{S} - t$, the space~$\xx_{\tt}$ forms the \emph{tiling flow} $(\xx_{\tt}, \Gamma_t)$; cf.~Solomyak~\cite{Solomyak:97}. 

\begin{remark}[Tilings and Delone multisets]\label{rem:tilingDelone}
Recall that $\Lambda\subset \R$ is called a \emph{Delone set} in~$\R$ if it is relatively dense and uniformly discrete. A~family $\boldsymbol{\Lambda}=(\Lambda_i)_{i\in\A}$ of subsets of~$\R$ is called a \emph{Delone multiset} in~$\R$ if each $\Lambda_i$, $i\in \A$, and $\bigcup_{i\in\A}\Lambda_i$ are Delone sets. Consider a minimal tiling flow of the form $(\xx_{\tt},\Gamma_t)$. Each element~$\mathcal{S}$ of~$\xx_{\tt}$ is a tiling. If we replace each tile $g+([0,\ell_i],i)$ in~$\mathcal{S}$ by the \emph{colored point} $(g,i)$, then $\mathcal{S}$ becomes a set of colored points~$\mathcal{S}'$ which can be viewed as the Delone multiset $\boldsymbol{\Lambda} = (\Lambda_i)_{i\in \A}$ by setting $\Lambda_i=\{g\,:\, (g,i) \in \mathcal{S}'\}$. This leads to the flow $(\xx_{\Lambda},\Gamma_t)$  on Delone multisets; see \cite[Section~2]{LeeMoodySolomyak:02} for a precise definition of such flows. It is not substantial if we deal with $(\xx_{\tt},\Gamma_t)$ or $({\xx_{\Lambda}},\Gamma_t)$ because these two systems are topologically conjugate; see \cite[Lemma~3.10]{LeeMoodySolomyak:03}. In the sequel (see in particular Section \ref{sec:critpure}), we will therefore freely use results on Delone multisets in the setting of tilings. The analog of uniform patch frequency in this setting is called \emph{uniform cluster frequency}.
Let  $P=(P_i)_{i\in\mathcal A}$ be a finite   cluster of points in a Delone multiset  $\Lambda$, where each  $P_i$ is the finite set of points of color~$i$ in the cluster~$P$.
For real numbers $y<z$, let
\[
 M_{[y,z]}(P)
  = \#\bigl\{t\in [y,z]:
       t+P_i\subseteq\Lambda_i
       \text{ for every }i\in\mathcal A\bigr\}.
\]
We say that $\Lambda$ has uniform cluster frequency if, for each nonempty finite cluster~$P$ of~$\Lambda$,
\[
\lim_{n\to\infty} \frac{ M_{[y_n,z_n]}}{z_n-y_n}
\]
exists for all sequences $y_n,z_n$ with $z_n-y_n\rightarrow\infty$ as $n\rightarrow\infty$.
\end{remark}

A~sequence   $w\in\A^\Z$ gives rise to tilings of~$\R$ as follows. We project the broken line~$\B(w)$ to the line~$\R\bw$ for some $\bw \in \R^d_{>0}$. This yields the collection
\begin{equation}\label{eq:tilingword}
\tt_\bw(w) = \{ (\tilde\pi_{\bw,\bw} [\bx,i],i) \; : \;  [\bx, i] \in \B(w) \}.
\end{equation}
Setting $\ell_i=|\tilde\pi_{\bw,\bw} [0,i]|$ and identifying $\R\bw$ with the real axis, $\tt_\bw(w)$~can be regarded as a tiling of~$\R$ with prototiles $([0,\ell_i],i)$ for $i\in \{1,\ldots,d\}$. We denote the associated tiling space by $\xx_\bw(w) = \xx_{\tt_\bw(w)}$.  We are interested in tiling spaces~$\xx_\bw(\omega)$ where $\omega$ is a limit word of a sequence~$\bsigma$ of substitutions. If $\bsigma$ is primitive, which we will always assume, then $X_{\omega}$ and, hence, $\xx_\bw(\omega)$ does not depend on the choice of the limit word, and we may write $\xx_\bw(\bsigma)=\xx_\bw(\omega)=\xx_{\tt_\bw(\omega)}$. For a primitive sequence~$\bsigma$ of substitutions and a positive vector~$\bw$, we will look at the \emph{$S$-adic tiling flow} $(\xx_\bw(\bsigma),\Gamma_t)$, which is a suspension flow of the $S$-adic system $(X_{\bsigma},\Sigma)$ discussed above.  Let $\ell:\mathcal A\to [0,\infty)$  be the roof function that  assigns the length  $\ell_i$ to the letter~$i$, for each letter in~$\mathcal A$.
The suspension space $\big\{(x,u):x\in X_{\bsigma},\ 0\leq u\leq \ell(x_0)\big\}\big/\!\sim$, where $\sim$ is the equivalence relation defined by
\[
(x,\ell(x_0))\sim(\Sigma x,0),  \mbox{ for } x\in X_{\bsigma},
\]
identifies with the tiling space $\xx_\bw(w)$.
 If $\bw=\bone$, then the suspension flow $(\xx_\bw(\bsigma),\Gamma_t)$ has constant roof function. Analogously to the symbolic case, if $\bsigma=(\sigma)$, then the flow $(\xx_\bw((\sigma)),\Gamma_t)=(\xx_\bw(\sigma),\Gamma_t)$ is called the \emph{substitutive tiling flow} of~$\sigma$.

\section{Word frequencies and balance}\label{sec:balance}
The existence of uniform word frequencies as well as balance, a property that will be defined below, are important properties of a biinfinite word. The present section contains preparatory results on these properties. We start with the following result on the existence of uniform word frequencies for elements of $S$-adic dynamical systems.

\begin{lemma}\label{lem:frequencies}
If $\bsigma$ is a sequence of substitutions for which the cone $\bigcap_{n\ge k} M_{[k,n)}\R^d_+$ is one-dimensional for each $k\in \N$, then each $w\in X_{\bsigma}$ has uniform word frequencies.
\end{lemma}

In the proof of \cite[Theorem~5.7]{Berthe-Delecroix} (see also \cite[Lemma~3.5.3]{Thus:20}), the one-sided case (i.e., $w\in \A^\N$) of Lemma~\ref{lem:frequencies} is established. The proof of the two-sided version is analogous, and we omit the details.

A pair of words $(u,v) \in \A^*\times \A^*$ with $|u|=|v|$ is called \emph{$C$-balanced} if 
\[
-C \le |u|_j - |v|_j \le C \qquad \text{for each } j\in \A.
\]
A language $\Lang \subset \A^*$ is called \emph{$C$-balanced} if each pair $(u,v)\in \Lang \times \Lang$ with $|u|=|v|$ is $C$-balanced. Finally, an infinite sequence $w\in \A^\Z$ is called \emph{$C$-balanced} if the language consisting of all finite subwords of~$w$ is $C$-balanced. 

We know from~\cite{BertheTijdeman:2003} that a $C$-balanced word $w\in \A^\Z$ always admits a uniform letter frequency vector~$\mathbf{f}$. More precisely, we have
\begin{equation}\label{eq:balanceprojection}
\Vert \mathbf{l}(w_k\cdots w_{n-1}) - (n{-}k)\, \mathbf{f} \Vert_\infty \le C
\end{equation}
for all $k,n\in\Z$ with $n\geq k$; see \cite[Proposition~2.2]{PoSt}.

We will need the following finiteness result on pairs of tips of the same height (w.r.t.\ some positive vector~$\bv$) that can occur in shifts of any broken line~$\B(w)$ with $C$-balanced $w\in\A^\Z$.

\begin{lemma}\label{lem:shift}
Let $\bv\in \R^d_{>0}$ be fixed. For each $w\in \A^\Z$, $k\in\Z$, set
\[
\mathcal{C}_k(w)=\{(\bx-\by,i,j) \;:\; \mathrm{int}(\tilde{\pi}_{\bv,\bv}[\bx,i]) \cap \mathrm{int}(\tilde{\pi}_{\bv,\bv}[\by,j]) \not=\emptyset, \;
[\bx,i] \in \B(w),\, [\by,j] \in \B(\Sigma^k w)
 \}.
\] 
For each $C\in \N$, the union 
\begin{equation}\label{eq:CWfinite}
\bigcup_{k\in \Z}\bigcup_{\substack{w\in\A^\Z \\ \text{ \rm $C$-balanced}}}\mathcal{C}_k(w)
\end{equation}
is finite (where the inner union is taken over all $C$-balanced words $w\in \A^\Z$).
\end{lemma}

\begin{proof}
Let $[\bx,i] \in \B(w)$, $[\by,j] \in \B(\Sigma^k w)$ for some $C$-balanced word $w\in \A^\Z$, $k\in \Z$.
The word~$w$ has a frequency vector~$\mathbf{f}$, and \eqref{eq:balanceprojection} gives that $\bx-\by = n \mathbf{f} + \bz$ for some $n \in \Z$, $\bz \in \R^d$ with $\|\bz\|_\infty \le 2C$.
For $\bv = \tr{}(v_1,\dots,v_d) \in \R_{>0}^d$, we have $\langle \mathbf{f}, \bv\rangle \ge \min_{a\in\A} v_a > 0$ (since $ \| \mathbf{f} \|_1=1$), thus
\[
|\langle \bx - \by, \bv\rangle| \ge |n| \min_{a\in\A} v_a - 2C\, \|\bv\|_1.
\]
If $\mathrm{int}(\tilde{\pi}_{\bv,\bv}[\bx,i]) \cap \mathrm{int}(\tilde{\pi}_{\bv,\bv}[\by,j]) \ne \emptyset$, then
\[
|\langle \bx - \by, \bv\rangle| \le \|\bv\|_\infty,
\]
thus $|n| \le (2C\|\bv\|_1+ \|\bv\|_\infty) / \min_{a\in\A} v_a$.
Since $\|\mathbf{f}\|_1 = 1$, we obtain that $\|\bx-\by\|$ has a bound that does not depend on the $C$-balanced word~$w$, which proves the lemma.
\end{proof}

We will apply this lemma for situations where $\bv$ equals the left eigenvector $\bv_\tau$ of the incidence matrix of a Pisot substitution $\tau$. In this case, the set $\mathcal{C}_k(w)$ in its statement is defined in terms of tips with the same $\tau$-height.

\section{Coincidences}\label{sec:coincidence}
In this section, we deal with notions of ``coincidences'' of unit tips that will be relevant for the proofs of our main results. 
The notion of coincidence   has been introduced in  \cite{Dekking1978}   for constant-length substitutions, and has inspired various   coincidence notions  for words, tilings, Delone  and Meyer  point sets in the setting of aperiodic order,  in terms of  algebraic, overlap, geometric coincidence, or else coincidence rank; 
see e.g. \cite{AI:01,Barge-Kwapisz:06,Ito-Rao:06,AL11,AL:2014,MT:2014,AkiBBLS,Akiyama2016,BeStTh,AM:2020,BST:23}.
In the sequel, we need the following notion of \emph{super coincidence} that goes back to Ito and Rao~\cite{Ito-Rao:06}. 

\begin{definition}\label{def:coincidence}
A~Pisot substitution  $\tau$ satisfies the  \emph{super coincidence condition} if, for each pair $([\bx,i],[\by,j])\in (\Z^d {\times} \A)^2$ of unit tips of the same $\tau$-height, there is $s=s([\bx{-}\by,i],[\mathbf{0},j])\in \N$ such that
\begin{equation}\label{eq:SCC}
E_1(\tau^s)[\bx{-}\by,i] \cap E_1(\tau^s)[\mathbf{0},j]
\end{equation}
contains at least one tip.
\end{definition} It is well known that the super coincidence condition is a criterion for pure discrete spectrum of the substitutive dynamical system defined in terms of~$\tau$; see e.g.~\cite{Ito-Rao:06} and Lemma~\ref{lem:SCCpure} below.

We prove that the constant $s$ in \eqref{eq:SCC} can be chosen uniformly for all pairs of tips that are  related to $C$-balanced sequences in~$\A^\Z$. 

\begin{lemma}\label{lem:finitem}
Let $\tau$ be a Pisot substitution satisfying the super coincidence condition, and pick a constant $C>1$. Then there is an explicitly computable constant $m=m(C,\tau)$ with the following property. For each $C$-balanced word $w\in \A^\Z$, each $k\in \Z$, and each pair $([\bx,i],[\by,j])\in \B(w) \times \B(\Sigma^k w)$ of the same $\tau$-height, the intersection
\begin{equation}\label{eq:E1intersection}
E_1(\tau^m)[\bx{-}\by,i] \cap E_1(\tau^m)[\mathbf{0},j]
\end{equation}
contains at least one tip of each type.
\end{lemma}

\begin{proof}
By the super coincidence condition, for each pair $([\bx,i],[\by,j])\in \B(w) \times \B(\Sigma^k w)$ of the same $\tau$-height, there is $s=s([\bx{-}\by,i],[\mathbf{0},j])\in \N$ such that \eqref{eq:SCC} contains a tip. But because $\tau$ is primitive, there is $t\in\N$ such that $\tau^t$ has positive incidence matrix. Thus \eqref{eq:SCC} contains a  tip of each type if we replace the power  $s([\bx{-}\by,i],[\mathbf{0},j])$ by $s([\bx{-}\by,i],[\mathbf{0},j])+t$. Since the set of such pairs $([\bx{-}\by,i],[\mathbf{0},j])$ is finite by Lemma~\ref{lem:shift}, the result follows by taking $m(C,\tau)$ equal to the maximum of the finitely many integers $s([\bx{-}\by,i],[\mathbf{0},j])+t$.
\end{proof}
Lemma \ref{lem:finitem} allows us to  introduce the following notion of a  coincidence exponent. This exponent is effectively computable.
\begin{definition}\label{def:exponent}
Let $\tau$ be a Pisot substitution satisfying the super coincidence condition,   and let $C>1$.  Let  
 $m=m(C,\tau)$  such that for each $C$-balanced word $w\in \A^\Z$, each $k\in \Z$, and each pair $([\bx,i],[\by,j])\in \B(w) \times \B(\Sigma^k w)$ of the same $\tau$-height, the intersection
$
E_1(\tau^m)[\bx{-}\by,i] \cap E_1(\tau^m)[\mathbf{0},j]
$
contains at least one tip of each type.
Such an integer $m$ is called  a \emph{coincidence exponent}.
\end{definition}

Let $w,w' \in \A^\Z$ be given, and consider the broken lines 
\begin{equation}\label{eq:nthtip}
\B(w)=\{[\bx_k,w_k]\,:\, k\in \Z\} \qquad\hbox{and}\qquad \B(w')=\{[\bx'_k,w'_k]\,:\, k\in \Z\}. 
\end{equation}
Here, $[\bx_k,w_k]$ and $[\bx'_k,w'_k]$ are the $k$-th tips of $\B(w)$ and $\B(w')$, respectively. We will often be interested in the density of common tips (called \emph{coincident tips}) of the  broken lines $\B(w)$ and~$\B(w')$. Thus we define the \emph{coincidence densities}
\begin{equation}\label{def:coincdens}
\cdens{N,i}(w,w') = 
\frac{\#\{-N \le k <N \,:\, [\bx_k,w_k]=[\bx'_k,w'_k] \text{ with } w_k=w_k'=i \}}{\#\{-N \le k <N \,:\, w_k=i\}}
\end{equation}
as the density of all coincident tips of type $i\in \A$, among all tips of type $i$ in the range of indices $\{-N,\ldots, N{-}1\}$, with $\cdens{N,i}(w,w') = 1$ if $w_k \ne i$ for all $-N \le k <N$. We need preliminary lemmas on coincidence densities. For technical reasons, we consider $\cdens{N,i}^{(+)}(w,w')$ and $\cdens{N,i}^{(-)}(w,w')$, which are defined analogously to $\cdens{N,i}(w,w')$ for the index ranges $k\in \{0,\ldots, N{-}1\}$ and $k\in \{-N,\ldots, -1\}$ respectively.

\begin{lemma}\label{lem:cd1}
Let $\sigma$  be a substitution over the alphabet~$\A$ and $w, w'\in\A^\Z$.
Suppose that there exists $\alpha \in (0,1]$ such that $\cdens{N,i}^{(+)}(w,w') \ge \alpha + o(1)$ for each $i \in \A$.   Then, we have 
\[
\cdens{N,i}^{(+)}(\sigma(w),\sigma(w')) \ge \alpha + o(1)
\]
for each $i\in \A$. An analogous result holds for $\cdens{N,i}^{(-)}(w,w')$.
\end{lemma}

\begin{proof}
We just prove the result for $\cdens{N,i}^{(+)}(w,w')$; the version for $\cdens{N,i}^{(-)}(w,w')$ can be established analogously. 

We use the notation \eqref{eq:nthtip} for the tips of the broken lines $\B(w)$ and $\B(w')$, and let $[\by_k,j_k]$ and $[\by'_k,j'_k]$ be the $k$-th unit tips of $\B(\sigma(w))$ and $\B(\sigma(w'))$ respectively.
Consider first $N' \ge 0$ such that $N' = |\sigma(w_0\cdots w_{N-1})|$ for some $N \ge 0$.
By the definition of the one-dimensional geometric realization of~$\sigma$ in \eqref{eq:geometricrealization}, this implies that 
\begin{equation}\label{eq:E1eingesperrt}
\{[\by_k,j_k] \,:\, 0\le k < N'\} = \bigcup_{k=0}^{N-1} E_1(\sigma)[\bx_k,w_k].
\end{equation}
If $[\bx_k,w_k] \in \B(w) \cap \B(w')$, $0 \le k < N$, is a coincident tip of the pair $(\B(w),\B(w'))$, then each tip in $E_1(\sigma)[\bx_k,w_k]$ is a coincident tip of the pair $(\B(\sigma(w)),\B(\sigma(w')))$, with index in $\{0,\ldots, N'{-}1\}$.
Thus each coincidence tip of type~$i$ of $(\B(w),\B(w'))$ of index $< N$ generates $|\sigma(i)|_j$ coincident tips of type~$j$ of $(\B(\sigma(w)),\B(\sigma(w')))$ of index $< N'$. By assumption, for each $i\in \A$, there exist at least $(\alpha+o(1)) \, |w_0\cdots w_{N-1}|_i$ coincident tips of type~$i$ with 
index $< N$ in $(\B(w),\B(w'))$. Thus $(\B(\sigma(w)),\B(\sigma(w')))$ contains at least
\begin{equation}\label{eq:nurN'}
\sum_{i\in \A} (\alpha+o(1))\, |w_0\cdots w_{N-1}|_i\, |\sigma(i)|_j = (\alpha+o(1))\,  |\sigma(w_0\cdots w_{N-1})|_j
\end{equation}
coincident tips of type~$j$ with index $< N'$. This implies that
\[
  \cdens{|\sigma(w_0\cdots w_{N-1})|,j}^{(+)}(\sigma(w),\sigma(w')) \ge \alpha + o(1).
\]

For arbitrary $N' \ge 0$, we have $N \ge 0$ such that $|\sigma(w_0\cdots w_{N-1})| \le N' < |\sigma(w_0\cdots w_N)|$; note that $N \to \infty$ when $N' \to \infty$. 
Then we have
\[
\cdens{N',j}^{(+)}(\sigma(w),\sigma(w')) \ge (\alpha + o(1))\, \frac{|\sigma(w_0 \cdots w_{N-1})|_j}{|\sigma(w_0\cdots w_{N})|_j} = \alpha + o(1).
\]
Indeed, the second inequality holds because, if $|\sigma(w_0 \ldots w_N)|_j \to \infty$, then
\[
  \frac{|\sigma(w_0 \cdots w_{N-1})|_j}{|\sigma(w_0\cdots w_{N})|_j} \ge \frac{|\sigma(w_0 \ldots w_N)|_j-\max_{i\in\A}|\sigma(i)|_j}{|\sigma(w_0\cdots w_N)|_j} = 1+o(1),
\]
and if $|\sigma(w_0 \cdots w_N)|_j$ is bounded, then $|\sigma(w_0 \cdots w_N)|_j = |\sigma(w_0 \cdots w_{N-1})|_j$ for all but finitely many~$N$.
\end{proof}

Using Lemma~\ref{lem:finitem}, we can improve Lemma~\ref{lem:cd1} if the words $w$ and $w'$ are balanced and $\sigma$ is a large power of a Pisot substitution satisfying the super coincidence condition.

\begin{lemma}\label{lem:cd2}
Let $\tau$  be a Pisot substitution satisfying the super coincidence condition, let $C>1$, and let $m=m(C,\tau)$ be  a coincidence  exponent (see Definition~\ref{def:exponent}).
Suppose that $w\in\A^\Z$ is $C$-balanced and let $k\in \Z$. 
Suppose that there is $\alpha \in [0,1]$ such that  $\cdens{N,i}^{(+)}(w,\Sigma^k w) \ge \alpha + o(1)$ for each $i\in \A$. Then, there is $\beta < 1$ depending only on $C$ and $\tau$, such that 
\[
\cdens{N,i}^{(+)}(\tau^m(w),\tau^m(\Sigma^k w)) \ge 1-\beta(1-\alpha) + o(1)
\]
for each $i\in \A$. An analogous result holds for $\cdens{N,i}^{(-)}(w,\Sigma^k w)$.
\end{lemma}

\begin{remark}
Note that $1-\beta(1-\alpha) > \alpha$ for $\alpha < 1$.
\end{remark}

\begin{proof}
Again we just prove the result for $\cdens{N,i}^{(+)}(w,w')$, with $w' = \Sigma^k w$.

Let $\sigma=\tau^{m}$. 
As in the proof of Lemma~\ref{lem:cd1}, consider first $N' = |\sigma(w_0\cdots w_{N-1})|$.
For each $i \in \A$,  let $b_i$ and $c_i$ be the numbers of coincident and noncoincident tips of type $i$, respectively, among the tips
$[{\bf x}_k, w_k]$ of  $\B(w)$ with index $0 \leq k  <N$.
One has $b_i+c_i= |w_0 \cdots w_{N-1}|_i$. We note that by assumption $b_i\geq (\alpha+o(1)) (b_i+c_i)$, and equivalently $c_i \leq (1-\alpha + o(1)) (b_i+c_i)$.
The coincidence tips of type $i$ contribute exactly
\begin{equation} \label{eq:nurN'tau}
b_i \cdot|\sigma(i)|_j
\end{equation}
tips of type~$j$ of index $< N'$ in the pair $(\B(\sigma(w)),\B(\sigma(w')))$.

Due to Lemma~\ref{lem:finitem}, also the noncoincident tips of $(\B(w),\B(w'))$ contribute to the coincident tips in $(\B(\sigma(w)),\B(\sigma(w')))$. Indeed, let $[\bx_k,w_k] \in \B(w)$ be a noncoincident tip of the pair $(\B(w),\B(w'))$ with $0\le k < N$. Then there exists $[\bx',i'] \in \B(w')$ of the same $\tau$-height. By Lemma~\ref{lem:finitem} (which we may apply by our assumptions), $E_1(\sigma)[\bx_k,w_k] \cap E_1(\sigma)[\bx',i']$ contains a common tip $[\by,j]$ for each $j\in \A$. In view of \eqref{eq:E1eingesperrt}, $[\by,j]$ is a coincident tip of $(\B(\sigma(w)),\B(\sigma(w')))$. Thus each noncoincident tip of $(\B(w),\B(w'))$ of index $< N$ contributes a coincident tip of type~$j$ with index $<N'$ in $(\B(\sigma(w)),\B(\sigma(w')))$.

Therefore, the number of non-coincident tips of type $j$ in $\B(\sigma(w))$ with indices $<N'$ is at most
\begin{align*}
    \sum_{i\in \A} c_i (\abs{\sigma(i)}_j-1) &\leq \sum_{i\in \A} c_i \abs{\sigma(i)}_j \bigg(1-\frac{1}{\max_{i,j}\abs{\sigma(i)}_j}\bigg)\\
    &\leq \sum_{i\in \A} (1-\alpha+o(1)) (b_i+c_i) \abs{\sigma(i)}_j \bigg(1-\frac{1}{\max_{i,j}\abs{\sigma(i)}_j}\bigg)\\
    &= \abs{\sigma(w_0\ldots w_{N-1})}_j (1-\alpha+o(1))\bigg(1-\frac{1}{\max_{i,j}\abs{\sigma(i)}_j}\bigg).
\end{align*}

As in the proof of Lemma~\ref{lem:cd1}, considering general $N' \ge 0$ only changes the $o(1)$ term, thus the lemma holds with $\beta = 1 - 1/\max_{i,j\in\A}|\tau^m(i)|_j$.

\end{proof}

\begin{namedthm}{Property (p)}\label{prop:p}
Let $S$ be a set of substitutions on the alphabet~$\A$, and let $\bsigma=(\sigma_n)_{n\in\N} \in S^\N$ be a sequence of substitutions. We say that $\bsigma$ satisfies \emph{Property~(p)} if there exists a Pisot substitution~$\tau$
\begin{itemize} \item with positive incidence matrix,
\item satisfying the super coincidence condition (see Definition \ref{def:coincidence}),
\item a  positive constant $C\in \N$, and a strictly increasing sequence $(n_k)_{k\in\N}$ of integers, such that $\Lang^{(n_k)}_{\bsigma}$ is $C$-balanced,
\item  and, for   $m=m(C,\tau)$  being  a coincidence exponent (see Definition \ref{def:exponent}), 
we have $\sigma_{[n_k-m,n_k)} = \tau^{m}$. 
\end{itemize}

If $\bsigma$ satisfies \emph{Property~(p)} for a Pisot substitution $\tau$, a constant $C\in \N$, and a sequence $(n_k)_{k\in\N}$, we will say that \emph{$\bsigma$ satisfies $P(\tau, C, (n_k)_{k\in\N})$}.
\end{namedthm}

Note that Property~(p) implies that $\bsigma$ is primitive and has a generalized right eigenvector~$\bu$  (by (\ref{eq:furst})). W.l.o.g.\ we will assume that $n_{k}-n_{k-1} \ge m$. 

\begin{lemma}\label{lem:estSubs}
Let $\bsigma=(\sigma_n)_{n\in\N}\in S^\N$ be a sequence of substitutions satisfying $P(\tau, C, (n_k)_{k\in\N})$. Let $(\omega^{(n)})_{n\in \N}$ with $\omega^{(n)}=\cdots\omega^{(n)}_{-1}.\omega^{(n)}_{0}\omega^{(n)}_{1}\cdots$ be a sequence of limit words for~$\bsigma$, and set 
\begin{equation}\label{eq:lambdanr}
\lambda_{r}^{(n)}= |\sigma_{[0,n)}(\omega^{(n)}_0\cdots \omega^{(n)}_{r-1})|.
\end{equation}
Then, there is $\beta < 1$, depending only on $C$ and~$\tau$, such that  the $2N$ tips around the origin in the broken lines~$\B(\omega)$ and $\B(\Sigma^{\lambda_{r}^{(n_k)}}\omega)$ are identical up to at most $2N \beta^k+ o(N)$ tips, where the implied constant does neither  depend on $r\in \N$, nor on $k \in \N$. In other words, 
\[
\cdens{N,i}\big(\omega,\Sigma^{\lambda_{r}^{(n_k)}}\omega\big) \ge 1- \beta^k + o(1) \qquad (i\in \A).
\]
\end{lemma}

\begin{proof}
This is an immediate consequence of the definition of Property~(p) and the two lemmas above.
\end{proof}

For each fixed $n\in \N$, the number of letters in $\sigma_{[0,n)}(i)$, $i\in \A$, is bounded. Thus, for each $n\in \N$, the set $\{\pm \lambda_{r}^{(n)} \,:\, r\in \N\}$ with $\lambda_{r}^{(n)}$ defined as in \eqref{eq:lambdanr} is a relatively dense subset of~$\R$.

We will now establish a tiling version of the coincidence results contained in Lemma~\ref{lem:estSubs}. Define
\[
D_x(\tt) = \{ T\in \tt\;:\; T+x \in \tt\}.
\]
Note that the size of $D_x(\tt)$ measures ``coincidences'' between the tilings $\tt$ and $\tt-x$. Let $([0,\ell_i],i)$ be the prototile of type~$i$ of $\tt\in \xx_\bw(\bsigma)$. By the existence of the uniform patch frequencies $\mathrm{upf}(\{T,T-x\})$, we get that 
\begin{equation}\label{eq:densdeftt}
\mathrm{dens}(D_x(\tt)):= \lim_{z\to\infty}\frac{|\mathrm{supp}(D_x(\tt)) \cap [-z,z]|}{2z} = \sum_{i=1}^d \mathrm{upf}(\{([{0},\ell_i],i),([x,x+\ell_i],i)\})\, |\ell_i|.
\end{equation}
(For any measurable set  $S \subset \mathbb{R}$, the notation $|S|$ stands for its Lebesgue measure.)
This notion of density is the analog of the coincidence density defined in \eqref{def:coincdens} for tiling spaces. According to the following result, it can be estimated in the same way as in the combinatorial setting of Section~\ref{sec:coincidence}; see, in particular, Lemma~\ref{lem:estSubs}.

\begin{lemma}\label{lem:manyCoinc}
Let $\bsigma=(\sigma_n)_{n\in\N}\in S^\N$ be a sequence of substitutions satisfying   Property (p), and more precisely, $P(\tau, C, (n_k)_{k\in\N})$. For $\bw\in\R_{>0}^{d}$ let $\tt_\bw(\omega)$ be the tiling of~$\R$ associated with the limit word~$\omega$ of~$\bsigma$ and number its tiles from left to right by~$T_s$, $s\in \Z$, in a way that the origin is the left endpoint of~$T_0$. Set 
\begin{equation}\label{eq:xikdef}
\xi_{r}^{(k)} = \sum_{s=0}^{\lambda_{r}^{(n_k)}-1} |T_s|,
\end{equation}
where $\lambda_{r}^{(n_k)}$ is defined  in \eqref{eq:lambdanr}. Then there is a constant $\beta < 1$ such that, for each $\bw\in\R^d_{>0}$, we have
\[
1 -\mathrm{dens}(D_{\pm \xi_r^{(k)}}(\tt_\bw(\omega))) = O(\beta^k),
\]
where the implied constant does not depend on $r\in \N$.
\end{lemma}

\begin{proof}
This follows immediately from Lemma~\ref{lem:estSubs}. Note that $D_x(\tt) = D_{-x}(\tt)-x$ holds by definition.
\end{proof}

As mentioned after Lemma~\ref{lem:estSubs}, the set $\{\pm \lambda_{r}^{(n_k)} \,:\, r\in \N \}$, with $\lambda_{r}^{(n_k)}$ as in \eqref{eq:lambdanr}, is relatively dense in~$\R$. This immediately implies that the same is true for $\{\pm \xi_{r}^{(k)} \,:\, r\in \N \}$, with $\xi_{r}^{(k)}$ as in~\eqref{eq:xikdef}.

\section{A criterion for pure discrete spectrum}\label{sec:critpure}
Let $\tt$ be a  (minimal) tiling in $\R$ and let $\xx_{\tt}$ be its orbit closure under the flow $\Gamma_t$.  If $\mu$ is a flow-invariant measure we get the tiling flow $(\xx_{\tt}, \Gamma_t,\mu)$. In the present section we will provide some general notions and results around the diffraction measure of tilings. In view of Remark~\ref{rem:tilingDelone}, we will freely switch between Delone multisets and  tilings. In particular, the Delone multiset $\boldsymbol{\Lambda}=(\Lambda_i)_{i\in \mathcal{A}}$ associated to the tiling~$\tt$ has uniform cluster frequency if $\tt$ has uniform patch frequency. It is known from Lee et al.~\cite{LeeMoodySolomyak:02} that, under mild conditions on~$\tt$ (see Proposition~\ref{prop:LeeEtAl}), discreteness of the diffraction measure of the Delone multiset~$\Lambda$ associated with~$\tt$ is equivalent to pure discrete spectrum of $(\xx_{\tt}, \Gamma_t,\mu)$; see also \cite[Section~7]{BaakeLenz:17} and the literature given there. Therefore, a~criterion of Gou\'er\'e~\cite{Gouere:05} for the discreteness of the diffraction measure will be useful for us in order to prove pure discrete spectrum results.

We now give the details, essentially following \cite{LeeMoodySolomyak:02}. A~Delone set~$\Lambda$ of~$\R$ has \emph{finite local complexity} if, for each $\ell>0$, there exist, up to translation,  only finitely many subsets in~$\Lambda$ contained in an interval of length at most~$\ell$.  We similarly define multiset Delone sets and  tilings with finite local complexity.
Let $\boldsymbol{\Lambda}=(\Lambda_i)_{i\in \mathcal{A}}$ be a  Delone multiset with  finite local complexity and  uniform cluster frequency.
Fix $i\in \mathcal{A}$. Then the \emph{autocorrelation measure}~$\gamma_i$ of~$\Lambda_i$ is given by 
\begin{equation}\label{eq:autocorrelationmeasure}
  \gamma_i = 
   \sum_{x \in \Lambda_i - \Lambda_i} \nu_i(x)\,\delta_x,
\end{equation}
with
\[
\nu_i(x)
  := \lim_{R\to\infty}
     \frac{\#\{z \in \Lambda_i \cap[-R,R] : z+x \in \Lambda_i\}}{2R}.
\]
It exists  by uniform cluster frequency.
Because $\gamma_i$ is positive definite (see e.g.~\cite[Section~9.1.1]{BaakeGrimm}), the Bochner--Herglotz theorem implies that its Fourier Transform $\widehat\gamma_i$ is a positive measure on~$\R$. This measure $\widehat\gamma_i$ is called the \emph{diffraction measure} of~$\Lambda_i$.  We  then say that  $\tt$ has   a \emph{discrete diffraction measure} if $\widehat{\gamma_i}$  is a pure point measure for every  $i \in \A$. 

We need the following equivalence between pure discrete spectrum and discreteness of the diffration measure, which  a version of \cite[Theorem~3.2]{LeeMoodySolomyak:02} for Delone sets.

\begin{proposition}
\label{prop:LeeEtAl}
Let $\boldsymbol{\Lambda}=(\Lambda_i)_{i\in\mathcal{A}}$ be a Delone multiset of $\R$ with 
uniform cluster frequency 
and finite local complexity. Then the associated flow $(X_{\boldsymbol{\Lambda}},\Gamma_t,\mu)$ has pure point spectrum if and only if the diffraction measure $\widehat\gamma_i$ is discrete for each $i\in\mathcal{A}$. 
\end{proposition}



In view of this result, to prove pure discrete spectrum of $(\xx_{\Lambda_i}, \Gamma_t,\mu)$, we are left with showing that the diffraction measure $\widehat\gamma_i$ is discrete. To this end we will use the following criterion of Gou\'er\'e~\cite{Gouere:05}. In its statement we use the notation
\[
\underline{\mathrm{dens}}(S) := \liminf_{z\to \infty} \frac{\#(S \cap [-z,z] )}{2z}
\]
for the \emph{lower density} of a (possibly infinite) subset~$S$ of a Delone set~$\Lambda$.

\begin{proposition}[weak 1-dimensional version of {\cite[Theorem~1.1]{Gouere:05}}]\label{prop:Gouere}
Let $\Lambda$ be a Delone set in $\R$ admitting an autocorrelation measure $\gamma$. If for each $\varepsilon > 0$ the set
\[
\{t\in \R \;:\; \underline{\mathrm{dens}}(\Lambda \setminus (\Lambda-t)) \le \varepsilon \}
\]
is relatively dense, then the diffraction measure $\widehat\gamma$ of $\Lambda$ is discrete.\footnote{In \cite{Gouere:05} a set with discrete diffraction measure is called \emph{Patterson set}.}
\end{proposition}

Using these ingredients we are now in a position to prove the following result.
We recall that the density of coincidences  $ D_x(\tt)$   is defined in  (\ref{eq:densdeftt}).
\begin{corollary}\label{cor_equivalence_purepoint_almostperiodic}
Assume that $\tt$ is a  minimal tiling with uniform patch frequencies and finite local complexity.
	If, for each $\varepsilon>0$, the set
\[
		\{x\in\mathbb{R} \mid {\dens} (D_x(\tt)) \geq 1- \varepsilon\}
\]
	is relatively dense in~$\mathbb{R}$,\footnote{This property is often called \emph{almost periodic}.} then $\tt$
    has pure point dynamical spectrum.
\end{corollary}

\begin{proof}
As above, let $\boldsymbol{\Lambda}=(\Lambda_i)$ be the Delone multiset associated with the tiling $\tt$.
In view of Remark~\ref{rem:tilingDelone}, 
it suffices to prove the result for~$\boldsymbol{\Lambda}$. 
Assume that for each $\varepsilon>0$ the set
\[
		\{x\in\mathbb{R} \mid {\dens} (D_x(\tt)) \geq 1- \varepsilon\}
\]
is relatively dense. 
This implies that for each $i\in\mathcal{A}$ and each $\varepsilon>0$ the set
\[
\{t\in \R \;:\; \underline{\mathrm{dens}}(\Lambda_i \setminus (\Lambda_i-t)) \le \varepsilon /  {\min_i \ell_i}\}
\]
is relatively dense. Applying Proposition~\ref{prop:Gouere}, this yields that $\widehat\gamma_i$ is discrete for each $i\in \mathcal{A}$.  Applying Proposition \ref{prop:LeeEtAl}, we now gain that $\Lambda_i$ has pure discrete spectrum for each $i\in\mathcal{A}$. By Proposition~\ref{prop:LeeEtAl} we finally get that $\boldsymbol{\Lambda}$ has pure discrete spectrum.
\end{proof}

To illustrate the power of Gou\'er\'e's result, we apply it to regular Toeplitz sequences. We refer the reader to Bruin~\cite[Section~4.5]{BruinBook} for an account on Toeplitz sequences.

\begin{example}[Regular Toeplitz sequences]
A word $w=\cdots w_{-1}.w_0w_1\cdots \in \mathcal{A}^\mathbb{Z}$ is called a {\em Toeplitz sequence} if for every $j\in \mathbb{Z}$ there exists a period $q_j\in\mathbb{N}$ such that $w_j=w_{j+kq_j}$ for all $k\in\mathbb{Z}$. The Toeplitz sequence $w$ is called {\em regular}, if for each $\varepsilon >0$ there exists $m\in \mathbb{N}$ such that 
\[
\lim_{N\to \infty} \frac {|\{j+ kq_j  \,:\, -m \le j \le m,\, k\in \mathbb{Z} \} \cap \{-N,\ldots, N\}|}{2N+1}  \ge  1-\varepsilon.
\]

A regular Toeplitz sequence $w$ defines the tiling $\tt = \{([0,1]{+}j, w_j)\,:\, j\in \mathbb{Z}\}$ which yields the tiling flow $(\xx_{\tt}, \Gamma_t, \mu)$ for the flow invariant measure $\mu$ (unique ergodicity is proved in \cite[Corollary to Theorem~5]{Jacobs-Keane}\footnote{Note that in this paper, the term ``almost periodicity'' is used for a different topology.}).  By regularity,   $\underline{\mathrm{dens}}(\tt \setminus (\tt-q_{-m}\cdots q_mj)) \le  \varepsilon $ for each $j\in\mathbb{Z}$, and $\{q_{-m}\cdots q_mj\,:\, j\in \mathbb{Z}\}$ is relatively dense in $\mathbb{R}$. Therefore, $\tt$ satisfies the conditions of Corollary~\ref{cor_equivalence_purepoint_almostperiodic}. Thus $(\xx_{\tt}, \Gamma_t, \mu)$ has pure discrete spectrum. Because each tile in $X_{\mathcal{T}}$ has length $1$, this immediately implies (see for instance the introduction of Sadun~\cite{Sadun:16}) pure discrete spectrum of the symbolic {\em Toeplitz shift} $(\overline{\{\Sigma^k w\,:\, k\in \mathbb{Z}\}}, \Sigma,\nu)$ equipped with the unique invariant measure~$\nu$. Note that the fact that a regular Toeplitz shift has pure discrete spectrum is a classical result of Jacobs and Keane~\cite{Jacobs-Keane}; see also \cite{Arbulu-Durand-Espinoza}, where $S$-adic methods are applied to prove this result.
\end{example}

\section{$S$-adic tiling flows with pure discrete spectrum}\label{sec:SadicPure}

This section contains our main results. After recalling   sufficient conditions for  the existence of uniform patch frequencies and unique ergodicity for $S$-adic tiling flows in Section~\ref{sec:UEpatch}, we establish our results on pure discrete spectrum of $S$-adic tiling flows. In Section~\ref{sec:combinatorial}, we  provide a simple set of  combinatorial conditions that    guarantee   that an $S$-adic tiling flow   has  pure discrete spectrum. The main idea here is to use Lemma~\ref{lem:manyCoinc}, in order to make sure that the conditions of Gou\'er\'e's criterion in Corollary~\ref{cor_equivalence_purepoint_almostperiodic} are satisfied. Finally, Section~\ref{sec:metric} contains a metric result on pure discrete spectrum that is achieved by showing that  the conditions of our combinatorial result are generic. 

\subsection{Patch frequencies and unique ergodicity}\label{sec:UEpatch}
We first give a criterion for the existence of uniform patch frequencies. It is well known that uniform patch frequencies imply unique ergodicity; see \cite[Theorem~3.3\footnote{This theorem holds for tilings with \emph{finite set of local patterns} and \emph{local isomorphism property}. Since we have only finitely many prototiles in $\tt\in \xx_\bw(\bsigma)$, we trivially have a finite set of local patterns for these tilings. The local isomorphism property states that each patch of a tiling $\tt\in\xx_\bw(\bsigma)$ occurs infinitely often in~$\tt$ with bounded gaps. Thus this property holds for $\tt\in \xx_\bw(\bsigma)$ because $X_{\bsigma}$ is primitive and, hence, uniformly recurrent. \label{foot:1}}]{Solomyak:97} and, in the context of symbolic systems, \cite[Proposition~5.1.21]{Fogg02}.  It is easy to see that Lemma~\ref{lem:frequencies} implies the following result.

\begin{proposition}\label{prop:factorFrequency}
Let $\bsigma$ be a sequence of substitutions for which the cone $\bigcap_{n\ge k} M_{[k,n)}\R^d_+ $ is one-dimensional for each $k\in \N$.  Then, for each $\bw\in \R^d_{>0}$, each tiling $\tt\in \xx_\bw(\bsigma)$ has uniform patch frequencies. 
\end{proposition}

Together with \cite[Corollary~3.5]{Solomyak:97}, we obtain the following result.

\begin{theorem}\label{eq:mufreq}
Let $\bsigma$ be a sequence of substitutions for which the cone $\bigcap_{n\ge k} M_{[k,n)}\R^d_+ $ is one-dimensional for each $k\in \N$. 
Then,   for   each $\bw\in \R^d_{>0}$,  the $S$-adic tiling flow $(\xx_{\bw}(\bsigma),\Gamma_t)$ is uniquely ergodic. Moreover, there is $\eta = \eta(\bsigma)$ such that, for any $\tt\in \xx_\bw(\bsigma)$, any $\tt$-patch $P$, and any $U \subset \R$ with $|U|<\eta$, the unique $\Gamma_t$-invariant measure $\mu_{\bsigma,\bw}$ satisfies
\[
\mu_{\bsigma,\bw}(X_{P,U}) = |U| \cdot \mathrm{upf}(P),
\]
where  the cylinder $X_{P,U}$ is defined in (\ref{eq:cylinder}), and $\mathrm{upf}$ is defined in \eqref{e:upf}.
\end{theorem}

\subsection{A combinatorial condition for pure discrete spectrum}\label{sec:combinatorial}
Our aim is to provide a quite easy to formulate sufficient condition for pure discreteness of the dynamical spectrum of an $S$-adic tiling flow. We need some preparations. Throughout this paper, we formulated several results that hold subject to the super coincidence condition (see Definition \ref{def:coincidence}). We now show that, for a Pisot substitution, this condition is equivalent to pure discrete spectrum of the underlying substitutive dynamical system, as well as to pure discrete spectrum of the underlying substitutive tiling flow. This is a generalization of \cite[Lemma~4.9]{BST:23} to the case of nonunimodular Pisot substitutions. The whole proof runs along the same lines as the proof of  \cite[Lemma~4.9]{BST:23}; however, some of the results need to be taken from other sources in the nonunimodular case. We therefore provide some details.

\begin{lemma}\label{lem:SCCpure}
Let $\tau$ be a Pisot substitution. Then the following assertions are equivalent:
\begin{itemize}
\item[(i)]  the shift $(X_{\tau}, \Sigma)$ has pure discrete spectrum;
\item[(ii)]  the flow $(\xx_{\bw}(\tau),\Gamma_t)$ has pure discrete spectrum for some $\bw\in \R^d_{>0}$;
\item[(iii)]  the flow $(\xx_{\bw}(\tau),\Gamma_t)$ has pure discrete spectrum for each $\bw\in \R^d_{>0}$;
\item[(iv)]  the substitution $\tau$ satisfies the super coincidence condition.
\end{itemize}
\end{lemma}

If one of the equivalent conditions of this lemma holds, we say that \emph{the substitution $\tau$ has pure discrete spectrum}.

\begin{proof}
Let $\bv$ be the left eigenvector of the dominant eigenvalue of $M_\tau$. The proof of the equivalence of (i) and (ii) is verbatim the same as in  \cite[Lemma~4.9]{BST:23}. The equivalence of (ii) and (iii) is the content of \cite[Corollary~3.2]{CS:03}. Finally, the equivalence of (ii) (with $\bw=\bv$) and (iv) follows from the equivalence of assertions (xiv) and (xxii) in \cite[Theorem~6.116]{Sing:06}; see also the comments on the equivalence between super coincidence condition and geometric coincidence condition before \cite[Definition~6.97]{Sing:06}.
\end{proof}

The following lemma, which makes use of the concepts developed in Section~\ref{sec:critpure}, shows that pure discrete spectrum of an $S$-adic tiling flow is equivalent to discreteness of its diffraction measure.  Thus, in order to show that a given $S$-adic tiling flow has pure discrete spectrum, it suffices to prove that it has discrete diffraction measure.

\begin{lemma}\label{lem:LeeSolomyak}
Let $\bsigma$ be a primitive sequence of substitutions for which the cone $\bigcap_{n\ge k} M_{[k,n)}\R^d_+ $ is one-dimensional for each $k\in\N$. Let $\omega$ be a limit word of $\bsigma$  and  let $\bw\in \R^d_{>0}$. Then $(\xx_{\bw}(\bsigma),\Gamma_t)$ 
has pure discrete measure-theoretic spectrum if and only if $\tt_\bw(\omega)$ has discrete diffraction measure.
\end{lemma}

\begin{proof}
First note that, because $\bsigma$ is primitive, in $\tt_\bw(\omega)$ each tile type occurs with bounded gaps. The fact that $\tt_\bw(\omega)$ has finite local complexity follows from the fact that only finitely many types of tiles occur in $\tt_\bw(\omega)$. Moreover, $\tt_\bw(\omega)$ has uniform patch frequencies by  Proposition~\ref{prop:factorFrequency}. Thus all the conditions of Proposition~\ref{prop:LeeEtAl} are satisfied, and our result follows from this proposition. (Observe the identification in Remark~\ref{rem:tilingDelone}.) 
\end{proof}

The conditions of the following theorem, which states essentially  that Property (p) implies  pure discrete measure-theoretic spectrum,
are lighter than the ones of \cite[Theorem~3.1]{BeStTh}.  On top of this, they contain the case of nonunimodular sequences of substitutions.
We recall that the coincidence exponent  $m(C,\tau)$ is defined in Definition \ref{def:exponent}. 

\begin{theorem}\label{th:sadicPDS}
Let $\bsigma=(\sigma_n)_{n\in\N}\in S^\N$ be a sequence of substitutions. Assume that there exists a Pisot substitution~$\tau$ with pure discrete spectrum, a   positive constant $C\in \N$, and an increasing sequence $(n_k)_{k\in\N}$ of integers such that $\Langsn{n_k}$ is $C$-balanced and $\sigma_{[n_k-m,n_k)} = \tau^{m}$ with the effectively computable constant $m=m(C,\tau)$.  
Then, for each $\bw\in \R^d_{>0}$, the $S$-adic tiling flow $(\xx_\bw(\bsigma),\Gamma_t)$ has  pure discrete measure-theoretic spectrum.
\end{theorem}

\begin{proof}
Suppose that $\bsigma$ satisfies the conditions of the theorem.
As mentioned after Lemma~\ref{lem:manyCoinc}, the set  $C_k=\{\pm \xi_{r}^{(k)} \,:\, r\in \N \}$, with $\xi_{r}^{(k)}$ defined as in \eqref{eq:xikdef}, is relatively dense in~$\R$. Moreover, by Lemma~\ref{lem:SCCpure}, the substitution~$\tau$ satisfies the super coincidence condition; it thus satisfies Property~(p). Hence, we may apply  Lemma~\ref{lem:manyCoinc} to infer that, for any $\varepsilon >0$, there is $k\in \N$ such that

\[
		 {\dens} (D_t(\tt_\bw(\omega))) \geq 1- \varepsilon\
\]
holds for each $t\in C_k$. Hence, because $\tt_\bw(\omega)$ admits the autocorrelation measure~$\gamma$ defined in~\eqref{eq:autocorrelationmeasure}, Corollary~\ref{cor_equivalence_purepoint_almostperiodic} can be applied to $\tt_\bw(\omega)$ to conclude that the diffraction measure $\widehat \gamma$ of $\tt_\bw(\omega)$ is discrete. The theorem now follows from Lemma~\ref{lem:LeeSolomyak}.
\end{proof}

\begin{remark}
Assume that $\bsigma \in S^\N$ satisfies the balance condition of Theorem~\ref{th:sadicPDS}. Then the language $\mathcal{L}^{(n_1)}_{\bsigma}$ is $C$-balanced for some $n_1 \ge 0$ and, hence, also $\mathcal{L}_{\bsigma}$ is finitely balanced. Thus Sadun~\cite[Theorem~1.1]{Sadun:16} yields that the $S$-adic tiling flows $(\xx_\bw(\bsigma),\Gamma_t)$, $\bw \in \R^d_{>0}$, are pairwise topologically (and hence, by unique ergodicity, measure theoretically) conjugate.
\end{remark}

\subsection{A metric result}\label{sec:metric}
By showing that the conditions imposed on~$\bsigma$ in Theorem~\ref{th:sadicPDS} are \emph{generic} for many natural measures on suitable spaces of directive sequences, we shall prove a metric version of Theorem~\ref{th:sadicPDS}. This leads to a pure discrete spectrum result that generalizes the according result in \cite[Theorem~3.5]{BST:23} to nonunimodular sequences of substitutions. 

Before we can state this result, we need some terminology; cf.\ \cite[Section~2]{BST:23}. Let $S$ be a set of substitutions and let $(D,\Sigma,\nu)$ with a shift invariant set $D\subset S^\N$ of sequences of substitutions and an ergodic shift invariant Borel probability measure~$\nu$.
We define the \emph{linear cocycle}~$Z$ over $(D,\Sigma,\nu)$~by
\[
Z:\, D \to \mathcal{M}_d, \qquad (\sigma_n)_{n\in\N} \mapsto\; ^t{\!M}_{\sigma_0},
\]
where $\mathcal{M}_d$ is the set of invertible $d{\times}d$ integer matrices.
Assume that $Z$ is \emph{log-integrable} in the sense that $\int_D \log \max(1,\|Z(x)\|)\, \mathrm{d}\nu(x) < \infty$.
Then the \emph{Lyapunov exponents}~$\vartheta_k(Z)$ of~$Z$ exist and are given for $k \in \{1,\ldots,d\}$ by
\[
\vartheta_1(Z) + \cdots + \vartheta_k(Z) = \lim_{n\to\infty} \frac{1}{n} \log \|\wedge^k Z(\Sigma^{n-1} \bsigma) \cdots \,Z(\Sigma \bsigma)\,Z(\bsigma)\| \quad \mbox{for $\nu$-almost all $\bsigma \in D$},
\]
where $\wedge^k$ denotes the $k$-fold exterior product.
We say that $(D,\Sigma,Z,\nu)$ satisfies the \emph{Pisot condition} if $\vartheta_1(Z) > 0 > \vartheta_2(Z)$. 

A~sequence $(\sigma_n)_{n\in\N}$ of substitutions is called a \emph{periodic Pisot sequence} if there is $k \ge 1$ such that the sequence has period~$k$ and $\sigma_0 \circ \sigma_1 \circ \cdots \circ \sigma_{k-1}$ is a Pisot substitution. We say that this periodic Pisot sequence has \emph{pure discrete spectrum} if the Pisot substitution $\sigma_0 \circ \sigma_1 \circ \cdots \circ \sigma_{k-1}$ has pure discrete spectrum.

\begin{definition}[Cylinder and follower set, positive range] \label{def:pr}
Let $(D,\Sigma,\nu)$ be a dynamical system with $D \subset S^{\N}$ and a shift invariant Borel measure~$\nu$. 
The \emph{cylinder set} of $(\omega_0,\dots,\omega_{n-1}) \in S^n$ is defined as 
 \[
[\omega_0,\dots,\omega_{n-1}] = \big\{(\upsilon_k)_{k\in\N} \in D\,:\, (\upsilon_0,\dots,\upsilon_{n-1}) = (\omega_0,\dots,\omega_{n-1})\big\},
\] 
and $\Sigma^n[\omega_0,\dots,\omega_{n-1}]$ is the \emph{follower set} of $(\omega_0,\dots,\omega_{n-1})$.
Moreover, we say that $(\omega_n)_{n\in\N}$ has \emph{positive  range} in $(D,\Sigma,\nu)$ if
\[
\inf_{n\in\N} \nu(\Sigma^n[\omega_0,\dots,\omega_{n-1}]) > 0.
\]
\end{definition}

To avoid pathological measures, we need to assume that the invariant measure $\nu$ in $(D,\Sigma,\nu)$ satisfies
\begin{equation} \label{e:abscontinuity}
\nu(E) = 0 \quad \Longrightarrow \quad \nu \circ \Sigma(E)=0 \qquad \mbox{for all measurable sets $E$}.
\end{equation}
Although $\nu \circ \Sigma$ is usually  not additive and therefore not a measure, we use the notation $\nu\circ \Sigma \ll \nu$, because \eqref{e:abscontinuity} is reminiscent of absolute continuity. 

We are now in a position to state our metric result.

\begin{theorem} \label{theo:main}
Let $D \subset S^{\N}$ be a shift-invariant set of sequences of substitutions equipped with an ergodic $\Sigma$-invariant Borel probability measure~$\nu$ satisfying $\nu \circ \Sigma \ll \nu$. Assume that the linear cocycle $(D,\Sigma,Z,\nu)$ defined by $Z((\sigma_n)_{n\in\N}) = \tr M_{\sigma_0}$ satisfies the Pisot condition, and that there is a periodic Pisot sequence in $D$ having positive range in $(D,\Sigma,\nu)$ and pure discrete spectrum. 
Then, for $\nu$-almost all $\bsigma\in D$, the $S$-adic dynamical system $(\xx_\bw({\bsigma}),\Gamma_t)$ has pure discrete measure-theoretic spectrum for each $\bw\in \R^d_{>0}$.  
\end{theorem}

The proof of this result runs along the lines of the proof of  \cite[Theorem~3.5]{BST:23}. However, because the combinatorial conditions in Theorem~\ref{th:sadicPDS} are lighter than the conditions in the corresponding theorems in \cite{BeStTh,BST:23}, our proof is easier.

We start with the following variant of  \cite[Lemma~5.2]{BST:23}. In its statement, we use the notation
\begin{equation}\label{eq_BC}
B_C = \{\bsigma \in S^\N \,:\, \mbox{$\Lang_{\bsigma}$ is $C$-balanced}\}.
\end{equation} 

\begin{lemma} \label{l:nuBC}
Under the assumptions of Theorem~\ref{theo:main}, we have $\lim_{C\to\infty} \nu(D \cap B_C) = 1$, in particular $D \cap B_C$ is $\nu$-measurable for all $C > 0$. 
\end{lemma}

\begin{proof}
Although the conditions are different (in particular, the substitutiuons in our directive sequences need not be unimodular), the lemma is proved \emph{verbatim} as \cite[Lemma~5.2]{BST:23}.
\end{proof}

\begin{proof}[Proof of Theorem~\ref{theo:main}]
By the assumptions of Theorem~\ref{theo:main}, $D$~contains a periodic Pisot sequence with positive range, i.e., there is a sequence $\btau = (\tau_n) \in D$ with the following properties:
\begin{itemize} 
\item[(a)] 
There is $j\ge 1$ such that $\Sigma^j \btau = \btau$ and $\tau_{[0,j)}$ is a  Pisot substitution with pure discrete spectrum;
\item[(b)] 
$\inf_{n\in\N} \nu(\Sigma^n[\tau_0,\dots,\tau_{n-1}]) > 0$. 
\end{itemize}
By Lemma~\ref{l:nuBC}  and (b), there is $C \in \N$ such that 
\[
\nu(D \cap B_C) > 1 - \inf_{n\in\N} \nu(\Sigma^n [\tau_0,\dots,\tau_{n-1}])
.
\]
Since $\tau_{[0,j)}$ is a Pisot substitution by~(a), \cite[Proposition~1.3]{CS:01} implies that it is primitive and, hence, there is $k \in \N$ such that $\tau_{[0,kj)}$ has positive incidence matrix. 
Set $h = kj$.  
Let $m=m(C,\tau_{[0,h)})$ be as in the statement of Theorem~\ref{th:sadicPDS}. W.l.o.g.~we may assume that $m\ge h$. We will show that the conditions of Theorem~\ref{th:sadicPDS} hold for almost all $\bsigma\in D$. One has 
\[
\nu(D \cap B_C) > 1-  \nu(\Sigma^m [\tau_0,\dots,\tau_{m-1}]).
\]
Thus $\nu(\Sigma^{m}[\tau_0,\dots,\tau_{m-1}] \cap B_C) > 0$ and, since $\nu \circ \Sigma^m \ll \nu$, $\nu([\tau_0,\dots,\tau_{m-1}]  \cap \Sigma^{-m}B_C) > 0$.
By ergodicity of~$\nu$ together with the Poincar\'e Recurrence Theorem, for almost all $\bsigma = (\sigma_n)_{n\in\N} \in D$ there is a strictly increasing sequence $(n_k)_{k\in\N}$ of integers such that  $\Sigma^{n_k-m} \bsigma \in [\tau_0,\dots,\tau_{m-1}] \cap \Sigma^{-m} B_C$, i.e., such that $(\sigma_0,\dots,\sigma_{n_k-1})$ ends with $(\tau_0,\dots,\tau_{m-1})$ and satisfies $\Sigma^{n_k} \bsigma \in B_C$. Thus almost every $\bsigma \in D$ satisfies the conditions of Theorem~\ref{th:sadicPDS} and, hence, the flow $(\xx_\bw({\bsigma}),\Gamma_t)$ has pure discrete measure-theoretic spectrum for each $\bw\in \R^d_{>0}$.
\end{proof}

\section{Applications}\label{sec:example}

\subsection{$S$-adic tiling flows defined in terms of the Reverse algorithm}

A~multidimensional continued fraction algorithm is a procedure that can be used in order to approximate a vector $\bx$ with irrational entries by a vector with rational entries all having the same denominator. Many of these algorithms do this by applying a sequence of matrices to the given vector~$\bx$; see for instance \cite[Section~9]{ABMST:25} for a treatment of multidimensional continued fraction algorithms in a context that is similar to ours. For most of the classical algorithms, like the algorithms of Jacobi--Perron, Brun, or Selmer, these matrices have determinant $\pm 1$. Since the theory developed in the present paper also applies to matrices with nonunit determinant, we want to apply it to an algorithm that also produces such \emph{nonunimodular} matrices.  An example of such an algorithm is furnished by the \emph{Reverse algorithm}, a two-dimensional continued fraction algorithm that has been introduced in \cite{AL18}. We define this algorithm in~$\mathbb{P}^2$ (rather than~$\mathbb{R}^2$) because in this setting the matrices it produces become immediately apparent. 

\begin{definition}[Reverse algorithm; see {\cite{AL18,ILT:25}}]
Let $\Lambda$ be the positive cone in $\mathbb{P}^2$, which is partitioned by the subcones 
\begin{align*}
\Lambda_1&=\{[x_0:x_1:x_2]\in\Lambda \,:\, 2x_0>x_0+x_1+x_2\},\\
\Lambda_2&=\{[x_0:x_1:x_2]\in\Lambda \,:\, 2x_1>x_0+x_1+x_2\},\\
\Lambda_3&=\{[x_0:x_1:x_2]\in\Lambda \,:\, 2x_2>x_0+x_1+x_2\},\\
\Lambda_4&=\{[x_0:x_1:x_2]\in\Lambda \,:\, 2x_i \le x_0 + x_1 + x_2 \, \text{ for all } i\in \{0,1,2\} \}.
\end{align*}
The \emph{Reverse algorithm} is defined by the map $F_\mathrm{R}:\Lambda \to \Lambda$, 
\begin{align}\label{eq:Frdef}
F_{\mathrm{R}}(x)
=\begin{cases}
[x_0-x_1-x_2:x_1:x_2] & \text{if } [x_0:x_1:x_2]\in\Lambda_1, \\
[x_0:-x_0+x_1-x_2:x_2] & \text{if } [x_0:x_1:x_2]\in\Lambda_2, \\
[x_0:x_1:-x_0-x_1+x_2] & \text{if } [x_0:x_1:x_2]\in\Lambda_3, \\
[-x_0+x_1+x_2:x_0-x_1+x_2:x_0+x_1-x_2] & \text{if } [x_0:x_1:x_2]\in\Lambda_4.
\end{cases} 
\end{align}
\end{definition}

It is easy to check that (we neglect sets of measure zero) $F_{\mathrm{R}}(\Lambda_i)=\Lambda$ holds for $i\in\{1,2,3,4\}$. 
To see how this algorithm ``generates'' a sequence of matrices, let 
\begin{align}\label{eq:coReverse}
A:\Lambda \to \{^t\!M_1,^t\!M_2,^t\!M_3,^t\!M_4\},\quad  \bx \mapsto \,^t\!M_i  \quad \text{if and only if} \quad \bx \in\Lambda_i \qquad(i\in\{1,2,3,4\}),
\end{align}
where
\begin{align}\label{eq:matricesM}
M_1=
\begin{pmatrix}
1 & 1 & 1\\
0 & 1 & 0\\
0 & 0 & 1
\end{pmatrix}, \quad 
M_2=
\begin{pmatrix}
1 & 0 & 0\\
1 & 1 & 1\\
0 & 0 & 1
\end{pmatrix}, \quad 
M_3=
\begin{pmatrix}
1 & 0 & 0\\
0 & 1 & 0\\
1 & 1 & 1
\end{pmatrix}, \quad 
M_4=
\begin{pmatrix}
0 & 1 & 1\\
1 & 0 & 1\\
1 & 1 & 0
\end{pmatrix}.
\end{align}
Then the \emph{projectivized version of the Reverse algorithm} $(\Lambda,F_\mathrm{R})$ is defined by the mapping
\begin{align*}
 F_{\mathrm{R}}: \Lambda \to\Lambda,\qquad \bx \mapsto \, ^t\!A(\bx)^{-1}\bx.
\end{align*}
The transposition in the definition of~$A$ in \eqref{eq:coReverse} is used because it entails that~$A$ forms a linear cocycle. The Reverse algorithm iterates~$F_{\mathrm{R}}$ on an element $\bx \in \Lambda$ and thereby generates a sequence of matrices taken from the set $\{M_1,M_2,M_3,M_4\}^\mathbb{N}$. It is proved in \cite{ILT:25} that the Reverse algorithm has an invariant measure $\mu_{\mathrm{R}}$ which is equivalent to the Lebesgue measure (when $\Lambda$ is identified with $\{\bx \in \mathbb{R}^2_{>0}\,:\, \|\bx\|_1=1 \}$).

We now superimpose combinatorial objects on the Reverse algorithm: Following \cite{ILT:25}, we attach a substitution over the alphabet $\A=\{1,2,3\}$ to each of the matrices it produces. In particular, set
\[ 
\sigma_1:
			\begin{cases}
				1\mapsto 1,\\
				2\mapsto 21,\\
				3\mapsto 31,\\
			\end{cases}  \qquad 
\sigma_2:
			\begin{cases}
				1\mapsto 12,\\
				2\mapsto 2,\\
				3\mapsto 32,\\
			\end{cases}  \qquad 
\sigma_3:
			\begin{cases}
				1\mapsto 13,\\
				2\mapsto 23,\\
				3\mapsto 3,\\
			\end{cases}  \qquad 
\sigma_4:
			\begin{cases}
				1\mapsto 23,\\
				2\mapsto 31,\\
				3\mapsto 12.\\
			\end{cases}   
\]
The incidence matrices of these substitutions are given by $M_1$, $M_2$, $M_3$, and $M_4$ from \eqref{eq:matricesM}, respectively. Thus the Reverse algorithm can be regarded as a system generating directive sequences of substitutions contained in $S^\N=\{\sigma_1,\sigma_2,\sigma_3,\sigma_4\}^\N$. In other words (see \cite[Section~11.6]{ABMST:25}), there is a conjugacy $\varphi: \Lambda \to S^\N$ such that diagram
\begin{equation}\label{eq:diagphis}
\begin{tikzcd}
\Lambda\arrow[r, "F_{\mathrm{R}}"]\arrow[d,"\varphi"] & \Lambda \arrow[d, "\varphi"] \\
S^\N \arrow[r, "\Sigma"]& S^\N
\end{tikzcd}
\end{equation}
commutes. Let $\nu_{\mathrm{R}}=\mu_{\mathrm{R}}\circ\varphi^{-1}$ be the pushforward measure of~$\mu_{\mathrm{R}}$ defined on $S^\N$.
Then each $\bx\in\Lambda$ has positive range (each branch   of $F_R$  is full, i.e.,  maps onto $\Lambda$ up to  zero measure  sets). Moreover, as $F_{\mathrm{R}}$ maps open sets to open sets, we have $\mu_{\mathrm{R}}\circ F_\mathrm{R}\ll\mu_{\mathrm{R}}$.  Moreover, by \cite[Theorem~1.4]{ILT:25}, we know that $(\Lambda,F_{\mathrm{R}},A,\nu_{\mathrm{R}})$ satisfies the Pisot condition.

We wish to apply our theory to  directive sequences $\btau\in S^\N$.  We consider the symbolic  cocycle $Z$  on $S^{ \mathbb N}$  which  satisfies    $Z \circ \varphi=A$  on $\Lambda$. To apply Theorem~\ref{theo:main}, we have to find a periodic Pisot sequence $(\tau)$ such that the substitution~$\tau$ has pure discrete spectrum. To this end, consider $\tau = \sigma_1\circ\sigma_2\circ\sigma_3$ and the associated  periodic sequence
${\mathbf \tau}=(\sigma_1,\sigma_2,\sigma_3) \in S^{\mathbb N}$.
Since $M_\tau$ is a Pisot matrix,  the sequence ${\mathbf\tau}$ is a periodic Pisot sequence, which has positive range by the above considerations.
From \cite[Section~6.3]{BST:23}, we know that the  Pisot substitution $\tau$ has pure discrete spectrum. Therefore, Theorem~\ref{theo:main} implies the following result.

\begin{theorem}\label{theo:r}
Let $(\Lambda,F_{\mathrm{R}},A,\mu_{\mathrm{R}})$ be the Reverse algorithm, set $S=\{\sigma_1,\sigma_2,\sigma_3,\sigma_4\}$, and let $\varphi$ be as above. Then 
$
(\Lambda,F_{\mathrm{R}},A,\mu_{\mathrm{R}})\overset{\varphi}{\cong} (S^\N,\Sigma,A,\nu_{\mathrm{R}}), 
$
and for $\mu_{\mathrm{R}}$-almost all $\bx\in \Delta$ the $S$-adic tiling flow $(\xx_\bw(\varphi(\bx)),\Gamma_t)$ has pure discrete spectrum for each $\bw\in\R_{>0}^3$. 
\end{theorem}

Of course, this can be stated purely in terms of directive sequences as follows. For instance, using the Bernoulli measure $\nu$ on $S^\mathbb{N}$ (which is different from $\nu_{\mathrm{R}}$) we gain the following corollary.

\begin{corollary}\label{cor:r}
If $S=\{\sigma_1,\sigma_2,\sigma_3,\sigma_4\}$, then for $\nu$-almost all $\btau\in S^\N$ the $S$-adic tiling flow $(\xx_\bw(\btau),\Gamma_t)$ has pure discrete spectrum for each $\bw\in\R_{>0}^3$. 
\end{corollary}

\subsection{$S$-adic tiling flows defined in terms of two substitutions}
Consider the alphabet $\mathcal{A}=\{1,2\}$ and define the substitutions
\[ 
\sigma_{\mathrm F}:
			\begin{cases}
				1\mapsto 12,\\
				2\mapsto 1,
			\end{cases}  \qquad 
\sigma_{\mathrm{TM}}:
			\begin{cases}
				1\mapsto 12,\\
				2\mapsto 21.
			\end{cases}   
\]
Here, $\sigma_{\mathrm F}$ is the \emph{Fibonacci substitution}, and $\sigma_{\mathrm{TM}}$ is the \emph{Thue--Morse substitution}. Each of these substitutions is well known and extensively studied in the literature; see for instance~\cite{Fogg02}. While~$\sigma_{\mathrm F}$ is unimodular and has pure discrete spectrum, $\sigma_{\mathrm{TM}}$ has a singular incidence matrix and does not have pure discrete spectrum. We are interested in $S$-adic sequences formed by these two substitutions, i.e., we set $S=\{\sigma_{\mathrm F},\sigma_{\mathrm{TM}}\}$ and consider directive sequences in $S^{\mathbb{N}}$. 
Our goal is to apply Theorem~\ref{th:sadicPDS} to such sequences. We start with the following auxiliary result (cf.~\cite[Proposition~5.1]{PoSt}).

\begin{lemma}\label{lem_FTMbalance}
Let $\bsigma=(\sigma_n)\in S^{\mathbb{N}}$. If $\sigma_m=\sigma_{\mathrm{TM}}$, then $\Langsn{m}$ is $2$-balanced.
\end{lemma}

\begin{proof}
Let $u, v \in \Langsn{m}$ be given. By the definition of $\Langsn{m}$ there exist $u_1,u_2,u_3,v_1,v_2,v_3 \in \A^*$ such that
$0\le |u_1|{+}|u_3|,|v_1|{+}|v_3|\le 2$ and $|u_2|=|v_2|$, such that
\[
u = u_1 \sigma_{\mathrm{TM}}(u_2) u_3 \quad\text{and}\quad  v = v_1 \sigma_{\mathrm{TM}}(v_2) v_3.
\]  
By the definition of $\sigma_{\mathrm{TM}}$ we have $|\sigma_{\mathrm{TM}}(u_2)|_i=|\sigma_{\mathrm{TM}}(v_2)|_i = |u_2|=|v_2|$ for each $i\in\A$. Therefore,
\[
\big|
|u|_i - |v|_i
\big| = \big| |u_1u_3|_i - |v_1v_3|_i  \big| \le 2,
\]
and the result follows.
\end{proof}

Because $\sigma_{\mathrm{F}}$ has pure discrete spectrum, Theorem~\ref{th:sadicPDS} and Lemma~\ref{lem_FTMbalance} yield the following result.

\begin{theorem}\label{thm:tmf}
Let $\bsigma\in \{\sigma_{\mathrm{F}},\sigma_{\mathrm{TM}}\}^{\mathbb{N}}$ be a directive sequence. 
There is an effectively computable constant $m$ such that the following holds: If $\bsigma$ contains infinitely many blocks $(\sigma_{\mathrm{F}}, \ldots, \sigma_{\mathrm{F}},\sigma_{\mathrm{TM}})$ of length $m$, then the $S$-adic tiling flow $(\xx_\bw(\bsigma),\Gamma_t)$ has  pure discrete measure-theoretic spectrum  for each $\bw\in\R_{>0}^2$.
\end{theorem}

It is easy to see that, for instance w.r.t.\ the Bernoulli measure on $S^\mathbb{N}$, almost every sequence $\bsigma\in S^\mathbb{N}$ has pure discrete spectrum. We also mention that Theorem~\ref{thm:tmf} remains true if $\sigma_{\mathrm{TM}}$ occurs only a finite number of times in $\bsigma$. Indeed, in this case the $S$-adic tiling flow $(\xx_\bw(\bsigma),\Gamma_t)$ is essentially substitutive. 

\begin{remark}
Theorem~\ref{thm:tmf} can be considerably generalized without much effort. Indeed, the following is true by similar arguments (to keep the exposition short, we omit the details). Let $\sigma_1$ be a Pisot substitution over an alphabet $\mathcal{A}$ having pure discrete spectrum, and $\sigma_2$ be a substitution over $\mathcal{A}$ having constant abelianization in the sense that  $\mathbf{l}(\sigma_2(i))=\mathbf{l}(\sigma_2(j))$ for all $i,j\in \mathcal{A}$. Let $\bsigma\in \{\sigma_{1},\sigma_{2}\}^{\mathbb{N}}$ be a directive sequence. Then, there is an effectively computable constant $m=m(\sigma_{1},\sigma_{2})$ such that the following holds: If $\bsigma$ contains infinitely many blocks $(\sigma_{1}, \ldots, \sigma_{1},\sigma_2)$ of length $m$, then the $S$-adic tiling flow $(\xx_\bw(\bsigma),\Gamma_t)$ has  pure discrete measure-theoretic spectrum  for each $\bw\in\R_{>0}^d$. 

According to the balance result in~\cite[Proposition~5.1]{PoSt}, a variant of Theorem~\ref{thm:tmf} can be established for $S=\{\sigma_{\mathrm{S},1},\sigma_{\mathrm{S},2},\sigma_{\mathrm{TM}}\}$, where $\sigma_{\mathrm{S},1}: 1 \mapsto 1,\, 2 \mapsto 21$ and $\sigma_{\mathrm{S},2}: 1 \mapsto 12,\, 2 \mapsto 2$ are the well-known {\em Sturmian substitutions} (see e.g.~\cite{Arnoux-Rauzy:91} for their relations to the classical continued fraction algorithm).
\end{remark}

\bibliographystyle{siam}  
\bibliography{pure}

\end{document}